\documentclass[12pt,reqno]{amsart}

\newcommand\version{December 22, 2026}

\usepackage{amsmath,amsfonts,amsthm,amssymb,amsxtra,esint}
\usepackage{bbm} 
\usepackage{hyperref}	

\usepackage{xfrac}

\newtheorem{theorem}{Theorem}
\newtheorem{proposition}[theorem]{Proposition}
\newtheorem{lemma}[theorem]{Lemma}
\newtheorem{corollary}[theorem]{Corollary}

\theoremstyle{definition}

\theoremstyle{remark}

\numberwithin{equation}{section}

\newcommand{\C}{\mathbb{C}}
\newcommand{\cl}{\mathrm{cl}}

\newcommand{\D}{\mathcal{D}}
\newcommand{\dd}{\,\mathrm d}
\renewcommand{\epsilon}{\varepsilon}

\newcommand{\ope}{\mathrm{op}}
\renewcommand{\phi}{\varphi}
\newcommand{\R}{\mathbb{R}}

\newcommand{\Z}{\mathbb{Z}}

\DeclareMathOperator{\Tr}{Tr}
\DeclareMathOperator{\tr}{tr}

\newcommand{\id}{\mathbbm 1}
\newcommand{\ave}[1]{\left\langle #1\right\rangle}

\usepackage{mathtools, todonotes, thmtools}\usepackage{tikz}
\usetikzlibrary{datavisualization}
\usetikzlibrary{datavisualization.formats.functions}
\usetikzlibrary{patterns}

\let\oldtocsection=\tocsection

\let\oldtocsubsection=\tocsubsection

\let\oldtocsubsubsection=\tocsubsubsection

\renewcommand{\tocsection}[2]{\hspace{0em}\oldtocsection{#1}{#2}}
\renewcommand{\tocsubsection}[2]{\hspace{1em}\oldtocsubsection{#1}{#2}}
\renewcommand{\tocsubsubsection}[2]{\hspace{2em}\oldtocsubsubsection{#1}{#2}}

\begin{document}
	
	\begin{titlepage}
		\huge \title[Sharp Lieb--Thirring inequalities]{Sharp Lieb--Thirring inequalities\\ via compensated dimensional lifting}
		\vspace{7cm}
	\end{titlepage}

	\author{Jonas W.~Peteranderl}
	
	\address[Jonas W.~Peteranderl]{CEREMADE, Universit\'e Paris Dauphine-PSL, Place de Lattre de Tassigny, 75016 Paris 16, France}
\email{peteranderl@ceremade.dauphine.fr}


\date{\version}

\begin{abstract}

We extend the range of sharp Lieb--Thirring inequalities below $\gamma=3/2$ by compensating for the loss of lowering the exponent $\gamma$ with an additional term when raising the dimension $d$. Since we lower $\gamma$ uniformly in $d\geq3$, we reach $\gamma=1$ in finitely many steps. Together with earlier results of Helffer and Robert and of Frank, Gontier, and Lewin, this settles the Lieb--Thirring conjecture in large dimensions. As a further consequence, in the considered range of parameters, we provide a new characterization of the sharp Lieb--Thirring deficits through a two-term distance that describes the cost of smoothing the potential and obtain sharp Lieb--Thirring inequalities in the kinetic energy form with an asymptotically optimal gradient correction.
\end{abstract}

\thanks{\copyright\, 2026 by the author. This paper may be reproduced, in its entirety, for non-commercial purposes.}
	
	\maketitle
	\setcounter{page}{1}

\section{Introduction}

\subsection{The semiclassical constant and our main result}
Let $d\geq1$ and $\gamma>0$. If $d=1$, assume $\gamma\geq1/2$ in addition. For a nonnegative potential $V\in L^{\gamma+d/2}(\R^d)$, the Lieb--Thirring inequality reads
\begin{equation}\label{eq:LT_ineq}  \Tr(-\Delta-V)_-^\gamma\leq L_{\gamma,d}\int_{\R^d} V(x)^{\gamma+d/2}\dd x\,.
\end{equation} 
Here $\Tr(-\Delta-V)_-^\gamma= \sum_j|\lambda_j(V)|^\gamma$, where the negative eigenvalues are counted with multiplicity, and $L_{\gamma,d}$ denotes the optimal constant. As is well known, the semiclassical asymptotics give $$ \lim_{h\downarrow0}h^d\Tr(-h^2\Delta-V)_-^\gamma = L^{\cl}_{\gamma,d}\int_{\R^d}V(x)^{\gamma+d/2}\dd x\,, \qquad L^{\cl}_{\gamma,d}\coloneqq\frac1{(4\pi)^{d/2}}\,\frac{\Gamma(\gamma+1)}{\Gamma(\gamma+1+d/2)}\,. $$ Applying~\eqref{eq:LT_ineq} to $h^{-2}V$ and letting $h\downarrow0$ yields $L_{\gamma,d}\geq L^{\cl}_{\gamma,d}$. Lieb and Thirring~\cite{LT} conjectured that $$L_{\gamma,d}=\max\{L^{\cl}_{\gamma,d},{L^{(1)}_{\gamma,d}}\}\,,$$ where $L^{(1)}_{\gamma,d}$ is the optimal constant for the lowest negative eigenvalue; see, for instance,~\cite{FLW,Fra21,Fra23} for background material.

The case $\gamma=1$ has a special role. In their proof of stability of matter, Lieb and Thirring~\cite{LT75} established the three-dimensional Lieb--Thirring inequality at $\gamma=1$ in its dual form as an inequality for the kinetic energy.

On the line $d=1$, Lieb and Thirring~\cite{LT} proved $L_{\gamma,1}=L^{\cl}_{\gamma,1}$ at $\gamma=3/2$ using trace identities~\cite{BF,ZF,GGKM}. Aizenman and Lieb~\cite{AL} extended the inequality to every $\gamma>3/2$. Laptev and Weidl~\cite{LW} proved the corresponding operator-valued inequality on the line, which on a separable Hilbert space $\mathcal H$ reads
\begin{equation}\label{eq:op_LT} \Tr_{L^2(\R^d;\mathcal H)}(-\Delta\otimes \mathbbm 1_{\mathcal H}-V)_-^\gamma \leq L^{\ope}_{\gamma,d}\int_{\R^d}\tr_{\mathcal H} V(x)^{\gamma+d/2}\dd x\,,
\end{equation} where $V(x)$ denotes a nonnegative operator-valued potential with finite integral on the right. Here $L^{\ope}_{\gamma,d}$ denotes the optimal constant, uniform over separable Hilbert spaces $\mathcal H$. For $\gamma\geq1$ it suffices to consider $\mathcal H=\C^m$ for arbitrary $m$, as we recall in Section~\ref{sec:prelim}. Taking $m=1$ gives $L_{\gamma,d}\leq L^{\ope}_{\gamma,d}$. Laptev and Weidl \cite{LW} used dimensional lifting to prove \begin{equation}\label{eq:old_range}
 L_{\gamma,d} =L^{\ope}_{\gamma,d}=L^{\cl}_{\gamma,d} \,,\qquad d\geq 1\,,\quad \gamma\geq 3/2\,.
\end{equation}

For a proof of the sharp one-dimensional operator-valued inequality by factorization, we refer to the work of Benguria and Loss \cite{BL00}. Related scalar and cumulative Gram matrix arguments appear in \cite{BL04,RS}. The operator-valued formulation is needed because separating a coordinate produces a potential acting on the Hilbert space of functions in that coordinate; see Section~\ref{sec:prelim}. We refer to the dimensional lifting argument of Laptev and Weidl as \emph{ordinary lifting}, to distinguish it from our compensated dimensional lifting. 

In this work, we extend the established range \eqref{eq:old_range} by developing a compensation technique.

\begin{theorem}[Sharp Lieb--Thirring inequalities]\label{thm:main} There exist computable constants $\varepsilon>0$ and $d_0\in\mathbb N$, $d_0\geq3$, such that
\begin{equation*}
 L_{\gamma,d} =L^{\ope}_{\gamma,d}=L^{\cl}_{\gamma,d} \,,\qquad d\geq 3\,,\quad \gamma\geq 1\,,
\end{equation*}
provided that
\begin{equation*} \mathrm{(i)}\ \gamma\geq3/2-\varepsilon\qquad\text{or}\qquad\mathrm{(ii)}\ d\geq d_0\,. \end{equation*} In particular, there are no non-zero  potentials that attain equality in the sharp Lieb--Thirring inequality~\eqref{eq:LT_ineq} or its operator-valued version \eqref{eq:op_LT}.
\end{theorem}

The  threshold $\gamma=1$ in~(ii) is optimal. Helffer and Robert~\cite{HR} proved $L_{\gamma,d}>L^{\cl}_{\gamma,d}$ for $d\geq2$ and $0<\gamma<1$. Moreover, Frank, Gontier, and Lewin~\cite{FGL21} showed that two separated wells beat the constant $L_{\gamma,d}^{(1)}$ for $\gamma>\max\{0,2-d/2\}$. Thus, the conjecture fails for $1/2<\gamma<1$ in dimension three and for $0<\gamma<1$ in dimensions $d\geq4$. 

With the recent breakthrough of Read and Schulz \cite{RS} for the sharp Lieb--Thirring inequality on the line for $\gamma=1$ and its extension to $1/2<\gamma<3/2$ in \cite{OAI1,OAI2}, the Lieb--Thirring conjecture has now been completely settled both on the line and in all sufficiently high dimensions. However, the constants in the regimes where the conjecture can be answered affirmatively differ. While on the line the constant $L_{\gamma,1}^{(1)}$ for one bound state is optimal for $1/2<\gamma<3/2$ and the semiclassical constant  $L_{\gamma,1}^{\cl
}$ for $\gamma\geq3/2$, Theorem~\ref{thm:main} concludes that $L_{\gamma,d}^{\cl
}$ is optimal for $d\geq d_0$ and $\gamma\geq1$.
\vspace{0.2cm}

\noindent{\bf Remark.}
Preliminary numerical estimates of the constants below suggest that the $d_0=10^{10^{15}}$ works. Since optimizing this bound with the current methods still remains far from the dimensions of physical interest for now, we do not track these constants here.

\subsection{The Lieb--Thirring deficit and a two-term distance}

To motivate the master inequality underlying compensated dimensional lifting, we first interpret its positive remainder in the context of quantitative stability inequalities. Rather than measuring distance to an optimizer, we measure the cost of approximating the potential by a slowly varying potential. This provides a quantity against which the loss due to a decrease in the exponent can be compared.

For a nonnegative potential
$V\in L^{\gamma+d/2}(\R^d)$, we define its \emph{deficit} by
\begin{equation*}
 \D_\gamma(V)\coloneqq L^{\cl}_{\gamma,d}\int_{\R^d} V(x)^{\gamma+d/2}\dd x-\Tr(-\Delta-V)_-^\gamma\,.
\end{equation*}
For $q=\gamma+d/2>1$,  we consider the following \emph{two-term distance}
\begin{equation}\label{eq:cost} I_\gamma(V)\coloneqq L^{\cl}_{\gamma,d}\inf_{W\geq0} \left(\|V^{q/2}-W^{q/2}\|_2^2+
 \frac{q}{\gamma}\|\nabla W^{(q-1)/2}\|_2^2\right).
\end{equation}
We require both terms to be finite. With this normalization, the choice $W=0$ gives precisely the semiclassical term in $\D_\gamma(V)$, while $W=V$, when admissible, measures slow variation.

The inequality arising from restricting the Lieb--Thirring inequality to the lowest eigenvalue is known to be sharp, which was proved by Keller \cite{Kel}. Carlen, Frank, and Lieb~\cite{CFL14} estimated the deficit of Keller's inequality by the distance of the potential from the set of minimizers, which were normalized with respect to a Lebesgue norm. Here we consider the full sum of eigenvalues.
The two terms in~\eqref{eq:cost} measure how closely $W^{q/2}$
approximates $V^{q/2}$ and how rapidly $W^{(q-1)/2}$ varies.

Related two-term remainders appear in conformally invariant inequalities~\cite{FP24,FPR25,KP26,Pet26a} and combine a quadratic term capturing small perturbations with a stronger non-quadratic norm capturing high oscillations; see also \cite{Pet26b} for a unified exposition. Serving a similar purpose as the stronger norm, the gradient term in~\eqref{eq:cost} penalizes rapid oscillations of $W^{(q-1)/2}$.

\begin{theorem}[Quantitative characterization]\label{intro:stability}
Assume the hypotheses of Theorem~\ref{thm:main} and let $\gamma\leq3/2$. There exist a universal constant $\alpha>0$ and a constant $C_d$ depending only on the dimension such that for nonnegative potentials
$V\in L^{\gamma+d/2}(\R^d)$ we have
\begin{equation}\label{eq:comp}
 \alpha I_\gamma(V)\leq\D_\gamma(V)\leq C_d I_\gamma(V)\,.
\end{equation}

\end{theorem}

The upper constant necessarily satisfies $C_d\geq d/2+\gamma-1$, even for scalar potentials, as we show after the proof of Theorem~\ref{intro:stability}. The same estimates hold (with the same constants) for every nonnegative $V\in L^q(\R^d,\mathfrak S^q(\mathcal H))$ on any separable Hilbert space $\mathcal H$, with the operator-valued definitions in Section \ref{sec:prelim}.

\subsection{Compensated dimensional lifting}
Unlike Theorem~\ref{intro:stability}, the following result assumes sharpness only in the preceding dimension. The remainder gained by dimensional lifting balances the loss caused by lowering the exponent, both measured in terms of the two-term distance in~\eqref{eq:cost}.

\begin{theorem}[Master inequality for compensated lifting]\label{thm:master_comp}
Let $d\geq3$, $0<\eta\leq1/2$, and $1+\eta\leq\gamma\leq\tilde\gamma\leq3/2$. Suppose that $L^{\ope}_{\tilde\gamma,d-1}=L^{\cl}_{\tilde\gamma,d-1}$. Then for every nonnegative potential $V\in L^{\gamma+d/2}(\mathbb R^d;\mathfrak S^{\gamma+d/2}(\mathcal H))$ we have
\begin{equation}\label{eq:master} \D_\gamma(V)\geq\bigg(c_d-\frac{B_d}{\eta} (\tilde\gamma-\gamma)\bigg) I_\gamma(V)\,,
\end{equation} where $c_d,B_d>0$ are computable and depend only on $d$. The coefficient is positive if $\tilde\gamma-\gamma<(c_d/B_d)\eta$.
\end{theorem}

If the latter condition is satisfied, the inequality~\eqref{eq:master} can be understood as a quantitative stability estimate in the spirit  of Bianchi and Egnell~\cite{BianchiEgnell}. As can be seen in Subsection~\ref{sec:periodic}, sharpness on $\R^{d-1}$ suffices also for the periodic version of this estimate.

Since $\eta\leq\gamma-1$, the decrease in the exponent permitted by~\eqref{eq:master} becomes arbitrarily small as $\gamma$ approaches one. Somewhat surprisingly, we can nevertheless lower the exponent by a fixed amount, independent of both the dimension and the exponent, until we reach $\gamma=1$.

\begin{theorem}[Uniform descent from arbitrary sharp inequalities]\label{thm:uniform}
There exists a universal constant $\delta>0$ such that for every $d\geq2$ and every $\gamma\in[1,3/2]$, with $\gamma'=\max\{1,\gamma-\delta\}$, the following implication holds
\begin{equation}\label{uniformstep}
 L^{\ope}_{\gamma,d}=L^{\cl}_{\gamma,d}
 \quad\Longrightarrow\quad
 L^{\ope}_{\gamma',d+1}=L^{\cl}_{\gamma',d+1}\,.
\end{equation}
\end{theorem}

Every improvement in the two-dimensional operator-valued inequality toward $\gamma=1$ yields a further gain in higher dimensions. Indeed, if $L^{\ope}_{\gamma_2,2}=L^{\cl}_{\gamma_2,2}$ for some $1<\gamma_2\leq3/2$, then iterating~\eqref{uniformstep} gives semiclassical sharpness in each dimension $d>2$ down to $\max\{1,\gamma_2-(d-2)\delta\}$.

The step in Theorem~\ref{thm:uniform} depends on unknown sharpness thresholds in finitely many dimensions. If we start at $(\gamma,d)=(3/2,2)$, we can specify a computable step along the entire iteration.

\begin{theorem}[Computable descent from dimension two]\label{thm:computabledescent}
There exists a computable universal $h>0$ such that, for every $d \geq2$, the exponent
$$ \gamma_d\coloneqq\max\{1, 3/2-(d-2)h\} $$ satisfies $L^{\ope}_{\gamma_d,d}=L^{\cl}_{\gamma_d,d}$.
\end{theorem}

Starting from the sharp operator-valued inequality of Laptev and Weidl at $(\gamma,d)=(3/2,2)$, this iteration reaches $\gamma=1$ after at most $\lceil1/(2h)\rceil$ lifts. Subsections~\ref{sec:gainstep} and~\ref{sec:high} give the dimension bound and the step $h$. Corollary~\ref{cor:uniform} strengthens Theorem~\ref{thm:uniform} by keeping a positive remainder.

A natural extension of Theorems~\ref{thm:uniform} and~\ref{thm:computabledescent} would be to give a computable descent step starting from any sharp operator-valued Lieb--Thirring inequality in the range of Theorem~\ref{thm:uniform}. We do not pursue this extension here. Another natural question is whether it is possible to start the descent in dimension one to lower the exponent $\gamma$ below $3/2$ in dimension two. This is part of a separate work in preparation with Dietze and Read \cite{DPR}.

\subsection{A kinetic consequence}
In high dimensions we obtain a positive correction whose optimal coefficient approaches the semiclassical prediction $(d-2)/(3d)$. Let $\omega_d$ be the volume of the unit ball in $\R^d$.

\begin{theorem}[Refined kinetic energy bound]
\label{thm:kinetic} Let $d\geq d_0$ and let $(u_j)$ be a finite or countable orthonormal family of functions in $L^2(\R^d)$ with $u_j\in H^1(\R^d)$ and $ \sum_j\|\nabla u_j\|_2^2<\infty$. Set $\rho(x)=\sum_j |u_j(x)|^2$. Then
\begin{equation}\label{eq:kinetic}
 \sum_j\|\nabla u_j\|_2^2\geq \frac{d}{d+2} \left(\frac{(2\pi)^d}{\omega_d} \right)^{2/d} \int_{\R^d}\rho(x)^{1+2/d}\dd x+\kappa_d\|\nabla\sqrt\rho\|_2^2\,.
\end{equation}
The optimal coefficients $\kappa_d$ for scalar families satisfy 
\begin{equation}\label{eq:best_asymp}
 \frac13-\frac23\sqrt{\frac2d}\leq\kappa_d\leq\frac{d-2}{3d}
 \,,\qquad d\geq \frac{d_0^2}{2}\,.
\end{equation}
\end{theorem}

We note that these bounds hold uniformly for all separable Hilbert spaces, with $\rho(x)=\sum_j u_j(x)u_j(x)^*$ and a trace in the integral.

\subsection{Background on the best constant} Here we give a short, non-extensive overview on previous results on Lieb--Thirring inequalities and their constants from the literature. 

When the sum is restricted to the $N$ lowest negative eigenvalues, let $L_{\gamma,d}^{(N)}$ denote the optimal constant in~\eqref{eq:LT_ineq}. For $\gamma>\max\{0,2-d/2\}$, Frank, Gontier, and Lewin~\cite{FGL25} proved that  $L_{\gamma,d}^{(2N) } >L_{\gamma,d}^{(N)}$ for every $N$. Consequently, every finite truncation has a strictly smaller sharp constant than the full inequality in the range given in Theorem \ref{thm:main}. For scalar potentials, it was proved in \cite{FGL} that the periodic formulation gives the same optimal constant. For numerical studies see, for instance, \cite{FGL,Lev}.

The sharp inequality on the line when restricting to the lowest eigenvalue goes back to Keller~\cite{Kel}. After Lieb and Thirring \cite{LT} proved that $L_{3/2,1}=L^{\cl}_{3/2,1}$, the next sharp case was found by Hundertmark, Lieb, and Thomas~\cite{HLT} who showed that $L_{1/2,1}=1/2$. At $\gamma=1$, Read and Schulz~\cite{RS} recently obtained $$ L_{1,1}=\frac{4}{3\sqrt3\,\pi}\qquad\text{and}\qquad
 \frac{L_{1,d}}{L^{\cl}_{1,d}}\leq\frac{2}{\sqrt3}
$$
for $d\geq1$. They obtained the second bound by applying the dimensional lifting developed by Laptev and Weidl~\cite{LW} to their operator-valued inequality on the line. For earlier applications of lifting to upper bounds on the Lieb--Thirring constants, see~\cite{HLW,DLL}. The intermediate values $1/2<\gamma<1$ and $1<\gamma<3/2$ were treated in \cite{OAI1,OAI2} showing that $L_{\gamma,1}=L^{(1)}_{\gamma,1}$, including  matrix-valued potentials.

Previous results for the kinetic inequality include the one-dimensional proof of Eden and Foias~\cite{EF} and its matrix extension by Dolbeault, Laptev, and Loss~\cite{DLL}. Frank, Hundertmark, Jex, and Nam~\cite{FHJN} refined Rumin's method~\cite{Rum} to obtain a dimension-independent upper bound on $L_{1,d}/L^{\cl}_{1,d}$. Carvalho Corso and Ried~\cite{CR} subsequently solved the variational problem arising in this approach and in the work of Hundertmark, Kunstmann, Ried, and Vugalter~\cite{HKRV23} on the Cwikel--Lieb--Rozenblum inequality. For $d=3$ and $\gamma=1$, Uyar~\cite{Uya} reports the most recent best upper bound for the ratio $L_{1,3}/L^{\cl}_{1,3}$, which lies below $1.13$.

The sharp gradient-corrected inequality of Carvalho Corso and Garrigue~\cite{CG} on the line involves a negative correction on the right. Nam~\cite{Nam} and Seiringer and Solovej~\cite{SS} obtain kinetic inequalities with a coefficient close to the classical one and an error involving the gradient of the square root of the density. The upper bound $(d-2)/(3d)$ in~\eqref{eq:best_asymp} is the coefficient of the von Weizs\"acker term in the Kirzhnits gradient expansion, which was computed by Salasnich~\cite{Sal}.

\subsection{Proof strategy}  Ordinary dimensional lifting preserves the exponent. Our aim is to lower the exponent by a fixed amount at each lifting step until we reach $\gamma=1$. To this end, we keep a positive remainder term in the lifting argument. We first show how this remainder compensates for the loss caused by lowering the exponent. The resulting improvement, however, deteriorates as $\gamma$ tends to $1$. To overcome this difficulty, we combine the remainders arising from successive lifting steps to obtain a refinement that is independent of both the dimension and the exponent. For technical convenience, several auxiliary bounds are proved for periodic potentials first and then transferred to $\R^d$.
\vspace{0.2cm}

\noindent{\bf The gain from lifting.}
Assume we know the sharp operator-valued inequality at exponent $\gamma$ in dimension $j$. Applying it in $j$ of the $d$ variables increases the exponent in the trace over the remaining variables from $\gamma$ to  $\gamma+j/2$, as in~\eqref{eq:prod_bound}.  The crucial observation in Section~\ref{sec:induction} is that for this new exponent we can perturb the potential while keeping the original semiclassical upper bound. This also explains why we start with dimension two. At $\gamma=3/2$, lifting from the line gives $\gamma+j/2=2$, where the coefficient in~\eqref{eq:trap_best} vanishes. Lifting from dimension two gives $\gamma+j/2=5/2$.

To understand what the perturbation is supposed to measure, fix a trial state with density~$\rho$. Choose $W$ so that its density agrees with $\rho$, that is, $qL^{\cl}_{\gamma,d}W^{q-1}=\gamma\rho$. The linear terms in $V-W$ then cancel in the variational principle. Convexity controls the cost of replacing $V$ by $W$, the first term in~\eqref{eq:cost}. For the second term, observe that $\sqrt\rho$ is proportional to $W^{(q-1)/2}$. Translating the state bounds the cost of translating $\sqrt\rho$. We linearize this bound at a smooth density to obtain the perturbation. Averaging over the choices of the added coordinates recovers the fraction $(d-j)/d$ of the full gradient energy.
\vspace{0.2cm}

\noindent{\bf The cost of lowering the exponent.} The formula~\eqref{mu} allows us to vary the exponent while keeping the spectral problem fixed. Differentiating the weight of a shift $u$ introduces $\log u$. To control the range of scales, Section~\ref{sec:finish} compares $\D_t/Q_t$ on intervals of potential heights with a fixed ratio of endpoints. Rescaling each interval to start at one removes its absolute scale from the comparison.

If we allow larger intervals, this reduces the error of joining them but at the same time increases the logarithmic loss. We first choose the width so that the error from joining consumes at most half the gain from lifting. Next, we lower the exponent sufficiently far to ensure that the remainder stays positive. This eventually gives Theorem~\ref{thm:master_comp}. The factor $1/\eta$ in~\eqref{eq:master} explains why repeating this argument alone does not give a uniform descent to one.
\vspace{0.2cm}

\noindent{\bf Uniform descent.}
In Section~\ref{sec:iteration}, we fix $\gamma>1$ and measure the possible excess relative to the average deficit on slices of codimension six. The exponent on these slices is $\gamma+3$, so we can reverse the construction of Section~\ref{sec:induction}. Given $W$, we now build a state with the prescribed semiclassical density. This bounds the slice deficit from above in terms of the same smoothing cost that the line deficit controls from below.

The deficit on the line is precisely the positive term retained in the next lift. Averaging a squared directional derivative costs a factor $1/d$, which the coefficient of order $d$ in the one-dimensional estimate compensates for. With the normalization in~\eqref{excess}, the comparison gives
$$
 m_{d+1}(\gamma)\leq (m_d(\gamma)-1)_+\,.
$$
Here $m_d(\gamma)=0$ means sharpness. Dimension seven is the natural starting point because the slices of codimension six are themselves lines. The fixed-dimensional argument gives an interval of sharpness there, and the spectral comparison bounds $m_7$ uniformly at the remaining exponents. If $m_d$ grows at most linearly with the distance below the sharp interval, subtracting one extends that interval by a fixed step, as in~\eqref{profile}. We obtain sharpness at one by passage to the limit from above.
\vspace{0.2cm}

\noindent{\bf The estimates at $\gamma=1$.}
Sections~\ref{sec:model}--\ref{sec:join} provide the two estimates used in Section~\ref{sec:finish}. They concern the size of the shifted deficit and the error of joining intervals. For $H=V+\Delta$, $\Pi=\id_{\{H>0\}}$ and a trial projection $\Gamma$, the variational loss is
$$
 \Tr H_+-\Tr H\Gamma=\||H|^{1/2}(\Pi-\Gamma)\|_{\mathfrak S^2}^2
$$
whenever the traces are finite. A change of occupation near zero costs little energy, so the loss alone gives poor control of the projection there. We localize in momentum and compare the potential with its value at the center of each packet. For the resulting constant potentials, small absolute energies restrict the momenta to thin spherical shells. The size of the intersection of two such shells gives the extra decay needed for summation in Subsection~\ref{sec:two}. Section~\ref{sec:join} then uses the same local projections to account for the overlap of adjacent intervals.

Squared gradients, squared finite differences, and squared commutators arise from the carr\'e du champ operators associated with different generators; see \cite{BE85}. Subsection~\ref{sec:cal} also expresses the oscillation energy through an integrated squared Hessian. A related use of the iterated carr\'e du champ operator appears in the proofs of improved interpolation inequalities in~\cite{DEL17,DEKL14}, for instance.
\vspace{0.4cm}

\noindent{\bf Acknowledgements.}
I am grateful to Rupert Frank for his suggestion to study quantitative remainders in Lieb--Thirring inequalities and to Jean Dolbeault for encouraging me to look for the ``square'' in an early version of the argument. I would also like to thank Charlotte Dietze, Larry Read, and Jonte Weixler for insightful discussions on related problems.
\vspace{0.2cm}

\noindent{\bf Funding.}
Partial support through the German Research Foundation grants FR~2664/3-1 and TRR~352-Project-ID~470903074, through the Studienstiftung des deutschen Volkes doctoral fellowship, and through the Fondation Sciences Math\'ematiques de Paris (FSMP) postdoctoral fellowship is acknowledged.
\vspace{0.2cm}

\noindent{\bf Use of AI.}
 The overall strategy of dimensional lifting in the spirit of \cite{LW} using compensation with quantitative remainder terms is due to the author. When exploring symmetry properties of another inequality using geometric methods with AI, the author realized the potential of one particular approach and transferred it to the Lieb--Thirring problem. The author further simplified the argument with the goal to use one inequality for the lifting procedure in the form of a refined Lieb--Thirring inequality. Further improvements such as computability and dimensional uniformity of the descent were developed in exchange with AI.

 GPT 6.3 Astra and earlier versions were used throughout the development of this paper as an auxiliary tool to explore and refine arguments, identify relevant literature, and assist in drafting and revising the exposition. The author takes full responsibility for the mathematical content and the final text.

\section{Preliminaries}\label{sec:prelim}

\subsection{Notation}
We write $A\lesssim B$ if $A\leq K B$ for a universal constant $K>0$. We write $A\asymp B$ if both $A\lesssim B$ and $B\lesssim A$. Subscripts on either symbol indicate the parameters on which the implicit constants may depend. Implicit constants may vary between estimates and are uniform in matrix size and period. We number fixed proof constants $K_1,K_2,\ldots$ locally in each subsection. Theorem constants such as $C_d$ in~\eqref{eq:comp} retain their meaning throughout.

First, we extend the notions introduced above to operator-valued potentials. We use the Fourier transform with kernel $e^{-ip\cdot x}$ and measure $(2\pi)^{-d}\dd p$ for the inverse Fourier transform. We write $\check f$ for the inverse Fourier transform of $f$. Recall that $q=\gamma+d/2$. Write $P=-i\nabla$, $H_V=V-P^2$, and define
\begin{equation*}
 \D_{\gamma,d}(V)\coloneqq L^{\cl}_{\gamma,d}\int\tr V(x)_+^q\dd x-\Tr (H_V)_+^\gamma\,.
\end{equation*}
Here $\mathcal H$ is a separable Hilbert space and $V\in L^q(\R^d;\mathfrak S^q(\mathcal H))$ is Hermitian, $\tr$ is the trace on $\mathcal H$, and $\Tr$ is the trace on $L^2(\R^d;\mathcal H)$. If $V\geq0$, the two-term distance is
\begin{equation}\label{cost:matrix}
 \begin{split}
 I_{\gamma,d}(V)\coloneqq L^{\cl}_{\gamma,d}\inf_{W\geq0}\bigg(&
 \int_{\R^d}\tr\big(V(x)^{q/2}-W(x)^{q/2}\big)^2\dd x\\
 &+\frac{q}{\gamma}\sum_{j=1}^d
 \int_{\R^d}\tr\big(\partial_j(W(x)^{(q-1)/2})\big)^2\dd x\bigg)\,.
 \end{split}
\end{equation}
The infimum is taken over measurable nonnegative Hermitian operator-valued functions $W$ for which both terms are finite, as in the scalar case. The approximation in the next subsection allows us to reduce the general case to estimates for finite matrices.

From now on, we call the trace $\Tr(H_V)_+^\gamma$ the \emph{pressure}. The identity is denoted as $\id$. We further write $[t]_{a,b}=\min(b,\max(a,t))$ for truncation to an interval, including degenerate intervals with infinite endpoints.
 We consider a dyadic sum of an \emph{oscillation energy} in which only the weights depend on $\gamma$. In sums indexed by $\ell$ alone, $\ell$ runs through the dyadic heights $2^k$, $k\in\Z$. For every $\ell>0$, let
\begin{align}
 c_\ell(t)&\coloneqq\min\bigg\{1,\bigg(\frac{t}{\ell}-1\bigg)_+\bigg\}\,,\notag\\
 \mathcal E_\ell(F)&\coloneqq\fint_{|z|<\ell^{-1/2}}\|F(\cdot+z)-F\|_2^2\dd z\,,\notag\\
 Q_{\gamma,d}(V)&\coloneqq\sum_\ell\ell^q\mathcal E_\ell(c_\ell(V))\,.
 \label{Q}
\end{align}
The quantity $c_\ell$ pairs the height interval $[\ell,2\ell]$ with the spatial scale $\ell^{-1/2}$.
Subscripts $1,2,\text{ and }\ope$ on matrix norms denote trace, Hilbert--Schmidt, and operator norms, respectively.
As is common practice, we apply scalar functions to matrices by spectral calculus.
The triangle inequality in $L^2$ gives $\mathcal E_m(F)\leq4\|F\|_2^2$. Since $c_\ell^2\leq\id_{(\ell,\infty)}$, summing the geometric series $\sum_{\ell<t}\ell^q\lesssim_q  t^q$ over the eigenvalues gives $Q_{\gamma,d}(V)\lesssim_q \int_{\R^d}\tr V(x)_+^q\dd x$.
For Hermitian matrices $A$ and $B$, with eigenvalues $a_i$ and $b_j$ and corresponding orthonormal eigenvectors $e_i$ and $f_j$, respectively,
\begin{equation}\label{eq:overlap}
 |\varphi(A)-\varphi(B)|_2^2
 =\sum_{i,j}|\varphi(a_i)-\varphi(b_j)|^2\,|\langle e_i,f_j\rangle|^2\,.
\end{equation}
Here $\langle e_i,f_j\rangle$ is the scalar product in the underlying finite-dimensional Hilbert space.

\subsection{Approximation and variational principles}
We use the usual form and variational principles; see, for instance,~\cite[Section~1.2]{FLW}. In particular, if $\gamma>1$, then we have
\begin{equation}\label{eq:dual}
 \Tr H_+^\gamma=\sup_{G\geq0}
 \left(\gamma\Tr HG-(\gamma-1)\Tr G^{\gamma/(\gamma-1)}\right).
\end{equation}
For $\gamma=1$, the corresponding supremum is taken over $0\leq G\leq I$, and the objective to maximize becomes $\Tr HG$. In both cases, finite-rank trial states with range in any form core suffice. Equivalently, the supremum of $\sum_j(\psi_j,H\psi_j)_+^\gamma$ over finite orthonormal families in the form core equals $\Tr H_+^\gamma$, by Jensen's inequality and approximation of spectral subspaces.

Let $\mathcal H$ be a separable Hilbert space and $\gamma\geq1$. A bound $\Tr(H_V)_+^\gamma+cQ_{\gamma,d}(V)\leq K\int\tr V(x)^q\dd x$, with $c\geq0$ and $K$ independent of matrix size, extends from bounded compactly supported nonnegative matrix-valued functions to every nonnegative $V\in L^q(\R^d;\mathfrak S^q(\mathcal H))$. For the usual form and spectral approximation, see, for instance,~\cite{FLW,LW}. Indeed, with $P_j$ the projections onto increasing finite-dimensional subspaces exhausting $\mathcal H$, define
$$
 V_j(x)\coloneqq\id_{\{|x|\leq j\}}P_j\min(V(x),jI)P_j\,.
$$
Dominated convergence gives $V_j\to V$ in $L^q(\R^d;\mathfrak S^q(\mathcal H))$. Since $q>d/2$ and $q\geq1$, H\"older's and Sobolev's inequalities give convergence in form norm. The variational principle gives lower semicontinuity of the trace. For the additional remainder in~\eqref{Q}, the continuous functional calculus and Fatou's lemma for the squared matrix entries, the integrals, and the dyadic sum give $Q_{\gamma,d}(V)\leq\liminf_j Q_{\gamma,d}(V_j)$. This proves the assertion. For signed potentials in $-\Delta+W$, use form order with $V=W_-$ whenever the form sum is defined and $W_-$ satisfies the stated integrability hypothesis.

We henceforth prove the estimates for finite matrices, uniformly in their size. For $c=0$ this proves that the optimal constant in~\eqref{eq:op_LT} is the supremum of the optimal constants for finite matrices.

We use the integral formula of Aizenman and Lieb~\cite{AL}, given by
\begin{equation}\label{eq:shift}
 t_+^\gamma=\frac{1}{\mathrm B(\gamma-\tilde\gamma,\tilde\gamma+1)}
 \int_0^\infty u^{\gamma-\tilde\gamma-1}(t-u)_+^{\tilde\gamma}\dd u
 \qquad \text{with}\quad \gamma>\tilde\gamma>0\,.
\end{equation}
Apply it to the spectrum and to the semiclassical expression, using $V-u\le(V-u)_+$ for the operator bound. Thus, $L^{\ope}_{\gamma,d}/L^{\cl}_{\gamma,d}\leq L^{\ope}_{\tilde\gamma,d}/L^{\cl}_{\tilde\gamma,d}$ for $\gamma>\tilde\gamma\geq1$.

\subsection{Periodic potentials}\label{sec:periodic}
For potentials of period $L$ in each coordinate, we work on the torus $\mathbb T_L^d=\R^d/(L\mathbb Z^d)$. The two-term distance in~\eqref{cost:matrix} uses spatial means, and the infimum is taken over $W$ on the same torus. In the following, we extend the periodic formulation of Frank, Gontier, and Lewin~\cite{FGL} to matrix-valued potentials. Write $\ave{\cdot}$ for the spatial mean on the torus. By standard Floquet theory (see, for instance,~\cite{Kuch16}), the Bloch decomposition represents the operator on $\R^d$ by operators with boundary conditions $u(x+Le_j)=e^{i\theta_j}u(x)$, where $\theta\in[0,2\pi)^d$. Equivalently, multiplication by $e^{-i\theta\cdot x/L}$ gives periodic functions and replaces $P$ by $P+\theta/L$. Below, when using the periodic gauge, we also denote the momentum shift $\theta/L$ by $\theta$. Write $\tau$ for the average of the traces of these operators over the phases with uniform probability measure, divided by $L^d$. Use spatial means and $\tau$ in place of integration and $\Tr$ in $\mathcal A,\mathcal E,Q,\D$, and use $\|Z\|_2^2=\ave{|Z|_2^2}$ for matrix-valued functions. All constants in the estimates below are independent of $L$ and the matrix size unless otherwise specified. For an operator $K$ commuting with translations by $L\mathbb Z^d$ and with square-integrable columns in the mean, we have
\begin{equation}\label{eq:columns}
 \|K\|_{2,\tau}^2\coloneqq\tau K^*K
 =\ave{\int_{\R^d}|K(y,x)|_2^2\dd y}_x\,.
\end{equation}
The Parseval identity for the Fourier series in the lattice variable gives~\eqref{eq:columns}; see, for instance,~\cite{Kuch16}. By polarization, for two such operators $K,J$,
$$
 \tau K^*J=\ave{\int_{\R^d}\tr(K(y,x)^*J(y,x))\dd y}_x\,.
$$
The same identities apply after composition with bounded spectral multipliers. By the Bloch decomposition and the spectral theorem, spectral calculus on $\R^d$ agrees with spectral calculus at each phase. In particular, a Fourier multiplier has momentum measure $\dd p/(2\pi)^d$ after phase averaging.

The equivalence of the periodic and Euclidean sharp constants follows by the argument of Frank, Gontier, and Lewin~\cite{FGL}, which applies to finite matrix-valued potentials as well. We recall the cutoff estimate used in this argument, since it is also needed for the upper bound in Theorem~\ref{thm:kinetic}. Let $H=H_V$ for bounded periodic $V$, and let $\zeta$ be a smooth cutoff supported in a cube of side $R$, equal to one except in a boundary strip of fixed width. Testing the cut problem by $\zeta H_+^{\tilde\gamma-1}\zeta$ in~\eqref{eq:dual}, with $H_+^0=\id_{\{H>0\}}$, gives the lower bound
$$
 \Tr\zeta H_+^{\tilde\gamma}\zeta-\tilde\gamma\Tr|\nabla\zeta| H_+^{\tilde\gamma-1}|\nabla\zeta|\,.
$$
Here the product rule gives the kinetic error, and Jensen's inequality bounds the power trace of the trial state. Dividing by $R^d$ and letting $R\to\infty$ gives $\tau H_+^{\tilde\gamma}$, since the local traces are finite and the boundary strip has volume $O(R^{d-1})$.

Conversely, repeat bounded compactly supported data on larger and larger cubes. Every fixed compactly supported orthonormal trial family is admissible at each phase for large cubes. For each fixed truncated matrix-valued function, the oscillation mean times the cube volume equals the full-space oscillation once the distance from the support to the cube boundary exceeds the displacement in the corresponding oscillation. Keeping finitely many terms and exhausting transfers any periodic lower bound $\D_{\gamma,d}\geq cQ_{\gamma,d}$, $c\geq0$, to space.

For integrals as well as means, we will use the translation estimate
\begin{equation}\label{translation}
 \ave{|M(x+z)-M(x)|_2^2}_x\lesssim_d (1+|z|^2)\mathcal E_1(M)\,.
\end{equation}

For $|z|\leq1$, insert an intermediate translate averaged over the ball with centre $z/2$ and radius $1/2$, and use Cauchy--Schwarz. Longer displacements are divided into $\lceil|z|\rceil$ equal steps. The squared norm then grows at most quadratically in the number of steps.

We abbreviate $Q_\gamma=Q_{\gamma,d}$. For signed periodic matrix-valued functions, the definition of $\D_z$ uses $V_+$ in the spatial mean of the power of the potential and $V$ in the trace.
We will often keep the exponent in the trace fixed at one and vary the weight of the shift $u$. For this purpose, set
\begin{equation}\label{mu}
 \dd\mu_z(u)\coloneqq z(z-1)u^{z-2}\dd u\,,\quad z>1,\ u>0\,,\qquad \text{and}\qquad \mu_1\coloneqq\delta_0\,.
\end{equation}
Hence, $\D_z(Z)=\int\D_1(Z-uI)\dd\mu_z(u)$ for $z\geq1$ by~\eqref{eq:shift}.

\subsection{Lifting on a product}
Writing $P^2=P_X^2+P_Y^2$ regards a function of $(x,y)$ as a function of $x$ with values in the Hilbert space of functions of $y$. The transverse operator $Z(x,\cdot)-P_Y^2$ then plays the role of an operator-valued potential. Uniformity in the matrix size permits exhaustion of its form domain by finite-dimensional subspaces.

Suppose the sharp bound holds at $\gamma$ in $j$ dimensions. Split the coordinates into $X$ of dimension $j$ and $Y$ of dimension $k=d-j$. For every bounded periodic Hermitian matrix-valued function $Z$, we have
\begin{equation}\label{eq:prod_bound}
 \tau(Z-P^2)_+^\gamma\leq L^{\cl}_{\gamma,j}
 \ave{\tau_Y(Z-P_Y^2)_+^{\gamma+j/2}}_X\,.
\end{equation}
This is the lifting argument of Laptev and Weidl~\cite{LW} applied at a fixed $Y$-phase. Restrict the transverse quadratic form to finite Fourier sums, apply the periodic matrix inequality in $X$ to its positive part, and use the min--max principle. Exhaustion of the transverse form domain, followed by normalization by the $Y$-volume and phase averaging, gives~\eqref{eq:prod_bound}.

\section{A quantitative lifting inequality}\label{sec:induction}

In~\eqref{eq:prod_bound} sharpness in $j$ variables leaves a pressure of order $r=\gamma+j/2$ in the other $d-j$ variables. When $r>2$, this second pressure admits a perturbation that recovers a gradient of the density. We construct the perturbation at a fixed phase, estimate its pressure, and then choose it using the trial density in all $d$ variables.

\subsection{The cost of a density at a fixed phase}

For nonnegative finite matrices $A$ and $B$, we have
\begin{equation}\label{affinity}
 \tr\sqrt A\sqrt B=\frac1\pi\int_0^\infty
 \inf_X\left(\tr AXX^*+t\tr B(I-X)^*(I-X)\right)
 \frac{\dd t}{t^{3/2}}\,.
\end{equation}
Indeed, in an eigenbasis of $A$ on the left and of $B$ on the right, the scalar minimum multiplying the squared overlap is $atb/(a+tb)$, interpreted as zero when $ab=0$. Integration gives $\sqrt{ab}$. The joint concavity of the left side is also the case $p=1/2$ of Lieb's concavity theorem~\cite{Lieb73}. The same calculation holds for positive finite-rank operators, by restricting to the sum of their ranges.

At a fixed phase, we integrate over the torus $\mathbb T_L^d$ without dividing by its volume. Let $T$ and $S$ be positive finite-rank operators with densities $A(x)=T^2(x,x)$ and $B(x)=S^2(x,x)$. In the formula for $\Tr TS$ restrict $X$ to multiplication operators. This gives $\Tr TS\leq\int_{\mathbb T_L^d}\tr\sqrt{A(x)}\sqrt{B(x)}\dd x\,.$
Indeed, the two costs become integrals of the matrix costs. The pointwise minimizer is measurable and bounded for fixed matrix size, since in the two bases its entries are those of the identity multiplied by $tb/(a+tb)$, taken as zero at a common zero. Equivalently, add a positive regularization to the denominator and pass to the limit. Taking $S$ to be the translate of $T$ by $h$ in coordinate $i$ and subtracting twice this inequality from the sum of squared norms yields
\begin{equation}\label{affshift}
 \int_{\mathbb T_L^d}|\sqrt{A(x+h e_i)}-\sqrt{A(x)}|_2^2\dd x
 \leq h^2\|[P_i,T]\|_{\mathfrak S^2}^2
\end{equation}
provided the range of $T$ lies in the Sobolev form domain at the fixed phase. Indeed, for $U_h=e^{ihP_i}$, the operator $S=U_hTU_h^*$ has density $A(x+he_i)$. In the periodic gauge, the scalar factor $e^{ih\theta_i}$ in $U_h$ cancels in this conjugation. The fundamental theorem of calculus applied to $U_hTU_h^*$ gives $\|S-T\|_{\mathfrak S^2}\leq |h|\|[P_i,T]\|_{\mathfrak S^2}$.

To use this estimate in a linear potential test, fix a smooth positive definite matrix-valued function $D$ on the torus. Define the Hermitian matrix-valued function $B_i$ by
\begin{equation}\label{afftest}
 D B_i+B_i D=-2\partial_i^2D\,.
\end{equation}
At each $x$, diagonalizing $D(x)$ gives the unique solution with entries $-2(\partial_i^2D(x))_{ab}/(d_a+d_b)$ in that basis, where $d_a>0$ are the eigenvalues of $D(x)$. The solution is Hermitian and smooth because the linear map $X\mapsto DX+XD$ is invertible. Then
\begin{equation}\label{eq:aff_dual}
 \Tr B_iT^2\leq\|[P_i,T]\|_{\mathfrak S^2}^2\,.
\end{equation}
Indeed, write $F_i(A)=\int_{\mathbb T_L^d}|\partial_i\sqrt{A(x)}|_2^2\dd x$. By~\eqref{affshift} and the difference quotient characterization of $H^1$, we have $F_i(A)\leq\|[P_i,T]\|_{\mathfrak S^2}^2$. The same difference quotients show that $F_i$ is subadditive. In fact, $|\sqrt A-\sqrt B|_2^2=\tr A+\tr B-2\tr\sqrt A\sqrt B$ is jointly convex by~\eqref{affinity} and homogeneous of degree one, hence subadditive.

We linearize $F_i$ at $D^2$, first assuming that $T$ has smooth range. For $t>0$, subadditivity gives
$F_i(D^2+tA)-F_i(D^2)\leq tF_i(A)$. The derivative $Z$ of $\sqrt{D^2+tA}$ at zero satisfies $DZ+ZD=A$. Thus, integration by parts and~\eqref{afftest} give
$$F_i(A)\geq -2\int_{\mathbb T_L^d}\tr((\partial_i^2 D)Z)\dd x =\int_{\mathbb T_L^d}\tr(B_i A)\dd x=\Tr B_iT^2\,, $$
which proves~\eqref{eq:aff_dual}. Approximating the finitely many eigenfunctions of $T$ in $H^1$ by smooth functions gives the general case, since both $T$ and its commutator converge in Hilbert--Schmidt norm.

For a smooth periodic density $\rho\geq0$, use $D=\sqrt{\rho+\epsilon I}$. We have
\begin{equation}\label{affrecover}
 \int_{\mathbb T_L^d}\tr B_i(x)\rho(x)\dd x\geq\int_{\mathbb T_L^d}\tr B_i(x)D(x)^2\dd x
 =\int_{\mathbb T_L^d}|\partial_i D(x)|_2^2\dd x\,.
\end{equation}
Indeed, applying the preceding derivative bound to the constant density $A=I$ gives $\int_{\mathbb T_L^d}\tr B_i\dd x\leq F_i(I)=0$. This gives the inequality since $\rho=D^2-\epsilon I$. Multiplying~\eqref{afftest} by $D$ and integrating by parts gives the equality. As $\epsilon\downarrow0$, $D\to\sqrt\rho$ in $L^2$ on the torus, so lower semicontinuity gives the gradient cost. We can use the same $D$ in every coordinate.

\subsection{A pressure estimate in the added variables}
The two estimates for $B_i$ have different roles. We use~\eqref{eq:aff_dual} here to bound the pressure after adding the perturbation. When we test that bound against a state of density $\rho$,~\eqref{affrecover} will give the gradient of $\sqrt\rho$.

Let $Z$ be a bounded periodic Hermitian matrix-valued function in $k$ dimensions and $B=\sum_{i=1}^k B_i$ with $B_i$ from~\eqref{afftest}. For $r>2$ we claim
\begin{equation}\label{field}
 \tau(Z+c_r B-P^2)_+^r\leq L^{\cl}_{r,k}\ave{\tr Z_+^{r+k/2}}\,.
\end{equation}
The proof uses a commutator calculation in the spirit of Harrell and Stubbe~\cite{HS} and of Stubbe~\cite{Stu}. For $m=r-1>1$, we have
\begin{equation}\label{trap}
 \frac{u_+^m+v_+^m}{2}-\frac{u_+^{m+1}-v_+^{m+1}}{(m+1)(u-v)}
 \geq c_r(u_+^{m/2}-v_+^{m/2})^2\,,
\end{equation}
where the left side is extended continuously to $u=v$. The best coefficient in this scalar inequality is
\begin{equation}\label{eq:trap_best}
 c_r=\min\left\{\frac{m-1}{2(m+1)},\frac{m-1}{3m}\right\}\,.
\end{equation}
The cases $v=0<u$ and $v\to u>0$ give the two upper bounds on $c_r$, respectively. For $v\leq0<u$, the left side is smallest at $v=0$. By symmetry and homogeneity, it remains to take $u=e^x$ and $v=e^{-x}$ with $x>0$. Set $f(t)=\sinh(x\sqrt t)/\sqrt t$ for $t>0$. Its power series has positive coefficients, so $f$ is increasing and convex. Put $a=(m+1)(1-2c_r)/2$. Multiplying~\eqref{trap} by $(m+1)\sinh x$ and expanding $\sinh x\cosh(mx)$ gives
$$
 a\sinh((m-1)x)\leq (a-1)\sinh((m+1)x)+2c_r(m+1)\sinh x\,.
$$
After division by $a(m-1)$, the coefficient of $f((m+1)^2)$ is $(a-1)(m+1)/(a(m-1))$. Substituting~\eqref{eq:trap_best}, we obtain
$$
 f((m-1)^2)\le(1-\lambda)f(1)+\lambda f((m+1)^2)\,,
 \qquad\text{where}\quad \lambda=\frac{(m-2)_+}{m+2}\,.
$$
This follows immediately since $(1-\lambda)+\lambda(m+1)^2=\max\{1,(m-1)^2\}$.

Write $H=Z+\alpha(c_r B-P^2)$, $\alpha>0$. In the periodic gauge, $P_i=-i\partial_i+\theta_i$ at phase $\theta$. A change of $\theta_i$ by $h$ changes $H$ by $-\alpha h(2P_i+h)$. By periodic unitary equivalence, the trace of $P_iH_+^r$ is periodic in $\theta_i$. Its derivative therefore integrates to zero over a period. The derivative of $P_i$ contributes $\tau H_+^r$. Symmetrizing the divided difference of $t_+^r$ in the other term gives
\begin{equation}\label{eq:phase_id}
 \tau P_i^2H_+^{r-1}-\frac{\tau H_+^r}{2r\alpha}
 =\sum_{x,y} E_{r-1}(x,y)|(P_i)_{xy}|^2\,.
\end{equation}
Here $x,y$ range over the eigenvalues of $H$ with multiplicities, $E_{r-1}(x,y)$ denotes the left side of~\eqref{trap}, and the sum includes the mean over phases divided by the volume of the cube, as in $\tau$. Locally in phase, isolate the finite cluster containing all nonnegative levels by a contour with lower boundary at a negative resolvent point. The projection is differentiable into the second-order Sobolev space on the cube by the resolvent identity. On its range the finite matrix derivative is given by divided differences, also at zero. Differentiating the projection gives the same formula for entries joining the cluster to its complement. The sums with one positive index converge by the Cauchy--Schwarz inequality since $P_i u$ is square integrable for every eigenfunction $u$ of $H$ with positive eigenvalue. Compactness gives a finite covering of the phase torus. This argument also justifies differentiation in $\alpha>0$.

Take $T=H_+^{(r-1)/2}$. Summing \eqref{eq:phase_id} over $i$ implies
$$\frac{(\alpha^{k/2}\tau H_+^r)'}{r \alpha^{k/2}} =c_r\tau BT^2-\sum_{i,x,y}E_{r-1}(x,y)|(P_i)_{xy}|^2\leq 0\,,
$$
by~\eqref{trap} and~\eqref{eq:aff_dual} averaged over phases. Apply the ordinary sharp bound at $r$ to $H/\alpha$. This bounds $\alpha^{k/2}\tau H_+^r$ by $L^{\cl}_{r,k}\ave{\tr(Z+\alpha c_rB)_+^{r+k/2}}$. Let $\alpha\downarrow0$ and use monotonicity to obtain~\eqref{field} at $\alpha=1$.

\subsection{Matching the trial density}\label{sec:match}
For $V\geq0$ and a nonnegative trial state $\Gamma$ with density $\rho=\Gamma(x,x)$, set
\begin{equation*}
 \mathcal G_\gamma(V,\Gamma)\coloneqq L^{\cl}_{\gamma,d}\ave{\tr V^q}
   +\gamma\tau\big((P^2-V)\Gamma\big)+(\gamma-1)\tau\Gamma^{\gamma/(\gamma-1)}\,.
\end{equation*}
At $\gamma=1$ omit the last term and impose $\Gamma\leq I$. Use traces of quadratic forms and include phase integration in the density. In the nonperiodic case, replace $\tau$ by $\Tr$ and spatial means by integrals over $\mathbb R^d$. In either case $\D_\gamma(V)=\inf_\Gamma\mathcal G_\gamma(V,\Gamma)$ by~\eqref{eq:dual} and its endpoint version.

\begin{lemma}[Quantitative lifting]\label{lift}
Let $1\leq \gamma\leq3/2$, $1\leq j<d$, $r=\gamma+j/2>2$, and assume semiclassical sharpness for operator-valued potentials at exponent $\gamma$ in dimension $j$. For bounded $V\geq0$, defined on a torus or compactly supported on $\R^d$, choose $W\geq0$ by $qL^{\cl}_{\gamma,d}W^{q-1}=\gamma\rho$. Then
\begin{equation}\label{initial}
 \mathcal G_\gamma(V,\Gamma)\geq L^{\cl}_{\gamma,d}\|V^{q/2}-W^{q/2}\|_2^2
 +\gamma c_r\left(1-\frac jd\right)\|\nabla\sqrt\rho\|_2^2
\end{equation}
for measurable families of trial states on a common finite set of Fourier modes on the torus and smooth compactly supported finite-rank trial states on space. These classes suffice for the infimum. In particular,
\begin{equation}\label{liftI}
 \D_\gamma(V)\geq\gamma c_r\left(1-\frac jd\right)I_\gamma(V)\,.
\end{equation}
\end{lemma}

\begin{proof}
The difference $\mathcal G_\gamma(V,\Gamma)-\mathcal G_\gamma(W,\Gamma)$ is the integral or mean of $L^{\cl}_{\gamma,d}\tr\big(V^q-W^q-qW^{q-1}(V-W)\big)\,.$
It dominates the first term of~\eqref{initial} by the two spectral bases in~\eqref{eq:overlap} and $2t^{q/2}\geq 2+q(t-1)$ for $t\geq0$.

It remains to bound $\mathcal G_\gamma(W,\Gamma)$. The perturbation in~\eqref{field} acts only in the added variables, so we average over the choice of these variables before testing with $\Gamma$.

On the torus, set $k=d-j$ and $D=\sqrt{\rho+\epsilon I}$. For every set $Y$ of $k$ coordinate directions, applying~\eqref{eq:prod_bound} and then~\eqref{field} in the variables of $Y$ gives
$$
 \tau\left(W+c_r\sum_{i\in Y}B_i-P^2\right)_+^\gamma
 \leq L^{\cl}_{\gamma,d}\ave{\tr W^q}\,,
$$
since the semiclassical constants multiply. By the variational principle, the pressure is convex in the potential for $\gamma\geq1$. Each coordinate occurs in a fraction $k/d$ of the sets $Y$. Averaging over these sets therefore gives
$$
 \tau\left(W+\frac{kc_r}{d}\sum_{i=1}^d B_i-P^2\right)_+^\gamma
 \leq L^{\cl}_{\gamma,d}\ave{\tr W^q}\,.
$$
Testing this inequality with $\Gamma$ and using~\eqref{affrecover}, we obtain
$$
 \mathcal G_\gamma(W,\Gamma)
 \geq \frac{\gamma kc_r}{d}\sum_{i=1}^d\ave{\tr B_i\rho}
 \geq \frac{\gamma kc_r}{d}\|\nabla D\|_2^2\,.
$$
Lower semicontinuity as $\epsilon\downarrow0$ proves~\eqref{initial}.

To justify taking the infimum over $\Gamma$ in the periodic case, restrict $V-P^2$ at each phase to an increasing sequence of finite-dimensional Fourier subspaces whose union is dense in the form domain. The corresponding optimal trial states are measurable by spectral calculus and have smooth densities. The restricted pressures increase to the full pressure by the min--max principle and monotone convergence.

On $\R^d$, enclose both supports strictly inside a period cell and use the same trial state at every phase in the physical gauge. Multiplying by the cell volume gives~\eqref{initial}. Smooth compactly supported trial states suffice by form approximation.

Finally, $\sqrt\rho=(qL^{\cl}_{\gamma,d}/\gamma)^{1/2}W^{(q-1)/2}$. Since $\gamma c_r(1-j/d)\leq1$, the right side of~\eqref{initial} dominates $\gamma c_r(1-j/d)$ times the cost of this $W$ in~\eqref{cost:matrix}. Taking the infimum over trial states proves~\eqref{liftI}.
\end{proof}

\section{Lowering the exponent in a fixed dimension}\label{sec:finish}

Lemma~\ref{lift} gives a remainder at the ingoing exponent $\tilde\gamma$. To see how much of it survives at $\gamma$, we compare $\D_t(V)/Q_t(V)$ at the two exponents. We first relate $Q_t$ to the distance in the lifting estimate. We then restrict the range of potential values so that the variation of the quotient can be controlled.

\subsection{Oscillation and the variational remainder}\label{sec:cal}
For an adjoint-preserving generator $A$, its \emph{carr\'e du champ operator} is $$\mathfrak c_A(F)=\frac12(A(F^*F)-(AF)^*F-F^*AF)\,.$$ For the Laplacian this is $\sum_i(\partial_iF)^*\partial_iF$. For twice the difference between ball averaging at radius $\ell^{-1/2}$ and the identity, expansion gives the ball average of $(F(x+y)-F(x))^*(F(x+y)-F(x))$. Its integrated trace is $\mathcal E_\ell(F)$, also for bounded measurable matrix-valued function whenever the integral is finite.

There is a useful way to recover both energies from second derivatives.
Write $\mathfrak c_A(F,G)$ for the sesquilinear polarization, which we set to be linear in $G$. For $A=\sum_i D_i^2$ with commuting $*$-derivations, the product rule applied twice gives
\begin{equation*}
 \mathfrak c_{A,2}(F)\coloneqq
 \frac12\big(A\mathfrak c_A(F)-\mathfrak c_A(AF,F)-\mathfrak c_A(F,AF)\big)
 =\sum_{i,j}(D_iD_jF)^*D_iD_jF\,.
\end{equation*}
This holds for derivatives in the position variables on smooth matrix-valued function and for $D_i=i[P_i,\cdot]$ on finite Fourier matrices. We first use derivatives in the position variables.

Let $S_t=e^{t\Delta}$. For square-integrable $F$ and $h>0$, integration by parts and the spectral theorem give
$$
 \|F\|_2^2-\|S_hF\|_2^2
 =2\int_0^h\|\nabla S_tF\|_2^2\dd t
 =4\int_0^\infty\min(t,h)\|\nabla^2 S_tF\|_2^2\dd t\,.
$$
By self-adjointness, the left side is half the average of $\|F(\cdot+y)-F\|_2^2$ against the heat kernel $g_{2h}(y)$. Restriction to $|y|<\sqrt h$ and the rescaled bound~\eqref{translation} show that it is comparable to $\mathcal E_{1/h}(F)$, with constants depending only on $d$. As a consequence, once Theorem~\ref{intro:stability} and~\eqref{intrinsic} below are proved, we obtain in the ranges of that theorem

\begin{equation}\label{heatdeficit}
 \D_\gamma(V)\asymp_d Q_\gamma(V)\asymp_d
 \sum_\ell\ell^q\int_0^\infty
 \min(t,\ell^{-1})\|\nabla^2 S_t c_\ell(V)\|_2^2\dd t\,.
\end{equation}
The time integral allows rough potentials. Only the smoothed functions $c_\ell$ are differentiated.

The heat flow in~\eqref{heatdeficit} acts on $c_\ell(V)$ rather than on the unweighted spectral projections. Indeed, for $V_\epsilon=1+\epsilon\cos x_1$, the derivative at $\epsilon=0$ of the positive spectral projection has Fourier matrix entry $1/(2(u-v))$ when $u=1-|p|^2>0>v=1-|p+e_1|^2$. Gaussian averaging of translation conjugations only multiplies this entry by $e^{-t}$. The squared response is not integrable near the transverse intersection of the two zero-energy spheres: in local coordinates it contains $\int_0^r\int_0^r(a+b)^{-2}\dd a\dd b$. In contrast, the weight $|u|+|v|$ makes this integral finite, and $Q_\gamma(V_\epsilon)=O(\epsilon^2)$.

For the descent we need the following estimate, independent of sharpness. For bounded nonnegative potentials of compact support or on a torus in dimension $d\geq3$ and uniformly for $1\leq\gamma\leq3/2$, we have
\begin{equation}\label{intrinsic}
 I_\gamma(V)\asymp_d Q_\gamma(V)\,.
\end{equation}
For the upper bound on $I_\gamma(V)$, we may choose $W$ with $\|W\|_{\infty,\ope}\lesssim_d\|V\|_{\infty,\ope}$.

We first smooth the dyadic pieces of $V$ independently. The main step is to reconstruct a single $W$ from the separate minimizers with a bound independent of $d$.

Set $\beta=(q-1)/2$ and $b_\ell(t)=t^\beta\phi(t/\ell)$, where $\phi(t)=\cos((\pi/2)\log_2 t)$ on $[1/2,2]$ and zero elsewhere. The two active cutoffs form a sine and cosine pair, so $\sum_\ell b_\ell(t)^2=t^{2\beta}$. For $B_\ell=b_\ell(V)$, set
\begin{equation}\label{mincost}
 R(V)\coloneqq\sum_\ell\inf_{A\in H^1}
 \left(\ell\|A-B_\ell\|_2^2+\|\nabla A\|_2^2\right).
\end{equation}
The minimizer is $A_\ell=(1-\Delta/\ell)^{-1}B_\ell=\int_0^\infty e^{-t}S_{t/\ell}B_\ell\dd t$. The Fourier multiplier of the minimum is $\ell|\xi|^2/(\ell+|\xi|^2)\asymp\ell(1-e^{-2|\xi|^2/\ell})$. Thus the heat kernel comparison above gives $R(V)\asymp_d\sum_\ell\ell\mathcal E_\ell(B_\ell)$.

We claim that $R(V)\asymp_d Q_\gamma(V)$. On the two adjacent intervals supporting $b_\ell$, we have $|b_\ell'|\lesssim_d\ell^{\beta-1}$ almost everywhere. Integrating over each interval bounds the increments of $b_\ell$ by a dimension-dependent multiple of $\ell^\beta$ times the sum of the absolute increments of $c_{\ell/2}$ and $c_\ell$. Apply~\eqref{eq:overlap} and~\eqref{translation} and sum.

Conversely, for $0\leq w<v$ with $v\geq\ell$, the reverse triangle inequality gives
$$
 \sum_{s\geq\ell}s^{-2\beta}|b_s(v)-b_s(w)|^2
 \geq (2v)^{-2\beta}(v^\beta-w^\beta)^2
 \geq c_d|c_\ell(v)-c_\ell(w)|^2\,.
$$
Indeed, the sum retains every nonzero component at $v$ and none occurs above $2v$. For the last step use $|c_\ell(v)-c_\ell(w)|\leq 2(1-w/v)$, by the Lipschitz bound if $v\leq2\ell$ and saturation otherwise. Applying~\eqref{eq:overlap} and~\eqref{translation} gives
$$
 \ell^q\mathcal E_\ell(c_\ell(V))
 \lesssim_d \sum_{s\geq\ell}(\ell/s)^{q-1}s\mathcal E_s(B_s)\,,
$$
which sums geometrically.

To prove $R(V)\lesssim_d I_\gamma(V)$, test~\eqref{mincost} with $b_\ell(W)$. For nonnegative matrices $U$ and $V$, we have
\begin{equation}\label{eq:bandlip}
 \sum_\ell\ell^j|b_\ell(U)-b_\ell(V)|_2^2
 \lesssim |U^{\beta+j/2}-V^{\beta+j/2}|_2^2\,,
 \qquad j=0,1\,.
\end{equation}
At most two terms are active at each $t>0$. Since $\ell\leq2t$ on their supports, differentiating $\ell^{j/2}b_\ell(t)$ with respect to $t^{\beta+j/2}$ gives a derivative of magnitude $\lesssim(\beta+1)/(\beta+j/2)\lesssim1$ since $q\geq5/2$. Integrate and apply~\eqref{eq:overlap}. Use $j=1$ for the approximation error and $j=0$ on difference quotients for the gradient, locally and then by exhaustion. Each $b_\ell(W)$ is square integrable since $W^{q/2}$ is.

The next estimate has a universal constant, which will matter in Section~\ref{sec:iteration}. Set $X=V^\beta$, $Y=(\sum_\ell A_\ell^2)^{1/2}$, $\nu=1/(q-1)$ and $W=Y^{2\nu}$. We claim that
\begin{equation}\label{independent}
 \|W^{q/2}-V^{q/2}\|_2^2+\|\nabla W^\beta\|_2^2\lesssim  R(V)\,.
\end{equation}
The resolvent contracts the $L^2$ and uniform norms. Consequently, $\|Y\|_2\leq\|X\|_2$ whenever $X$ is square integrable. Since $\|A_\ell\|_{\infty,\ope}\le(2\ell)^\beta$ and terms with $\ell>2\|V\|_{\infty,\ope}$ vanish, $W$ satisfies the asserted uniform bound. Each $A_\ell$ is positive. By Lieb's concavity theorem~\cite{Lieb73}, $(A,B)\mapsto|\sqrt A-\sqrt B|_2^2$ is convex and homogeneous of degree one, hence subadditive. Apply this to $A_\ell^2$ and its translates, first in finite sums. Passage to the limit and difference quotients give $\|\nabla Y\|_2^2\leq\sum_\ell\|\nabla A_\ell\|_2^2$.

To estimate the approximation error, take $(T,Z)=(A,Y)$ or $(B,X)$. At each point, $T_\ell^2\leq Z^2$ and $T_\ell^2\le(2\ell)^{q-1}I$. Set $M=T_\ell^2$, $h=(2\ell)^{q-1}$ and $P=\id_{\{Z^2\leq h\}}$. Splitting a vector $v$ at $P$ and applying the two bounds separately gives
$$
 |M^{1/2}v|^2\leq 2|ZPv|^2+2h|(I-P)v|^2\,.
$$
Thus $M\leq2\min(Z^2,hI)$ even when $M$ and $Z$ do not commute. Hence,
$$
 \sum_\ell\ell^{-1}T_\ell^2
 \leq 2\sum_\ell\ell^{-1}\min\big(Z^2,(2\ell)^{q-1}I\big)
 \lesssim  Z^{2-2\nu}\,.
$$
At each eigenvalue $z>0$ of $Z$, the last bound follows by summing the two geometric series on either side of $2\ell=z^{2\nu}$. Both sums are uniform since $q-2\geq1/2$.

Hence, the row $(\ell^{-1/2}Z^{\nu-1}T_\ell)_\ell$ has bounded norm, with inverse powers zero on the kernel. Write $E_\ell=A_\ell-B_\ell$ and expand $Y^2-X^2=\sum_\ell(A_\ell E_\ell+E_\ell B_\ell)$ between eigenvectors of $Y,X$. For distinct eigenvalues $y,x$ the multiplier converting the entry to that of $Y^{1+\nu}-X^{1+\nu}$ is bounded by $\max(x,y)^{\nu-1}$. On the first sum use $y^{\nu-1}$ and on the second $x^{\nu-1}$, the corresponding entries vanishing at zero. Equal eigenvalues give zero difference. Applying the row bound and its adjoint yields
$$
 \|W^{q/2}-V^{q/2}\|_2^2=\|Y^{1+\nu}-X^{1+\nu}\|_2^2
 \lesssim \sum_\ell\ell\|E_\ell\|_2^2\,.
$$
Together with the gradient bound for $W^\beta=Y$, this proves~\eqref{independent}. The bound $R(V)\lesssim_d Q_\gamma(V)$ and $q/\gamma\leq1+d/2$ now give~\eqref{intrinsic}.

\subsection{Shifts and cuts}

Let $d\geq3$, $1\leq\gamma\leq3/2$ and let $V\geq0$ be a bounded periodic matrix-valued function. The constants $C_{\rm sp}(d)$ and $C_{\rm join}(d)$ below depend only on $d$. Both estimates are uniform in the period and matrix size and require no sharpness assumption. The first allows us to vary the shift measure $\mu_\gamma$ from~\eqref{mu} even when the shifted deficit changes sign. The second allows us to work on intervals of bounded height ratio. We prove them in Sections~\ref{sec:packets} and~\ref{sec:join}, respectively.

\begin{proposition}[Spectral comparison]\label{prop:shiftcomparison}
We have
\begin{align}
 \int_{[0,\infty)}|\D_1(V-uI)|\dd\mu_\gamma(u)&\leq C_{\rm sp}(d) Q_\gamma(V)\,,\label{eq:reversetrial}\\
 |\D_\gamma(V)|&\leq C_{\rm sp}(d) Q_\gamma(V)\,.\label{eq:rough}
\end{align}
The second estimate follows from the first by~\eqref{mu}.
\end{proposition}

\begin{proposition}[Joining truncation intervals]\label{join}
For every integer $k_0\geq2$, we have
\begin{equation}\label{eq:join}
 \frac1{k_0}\sum_{\lambda\in2^\Z}\D_\gamma(W_\lambda)
 \leq\D_\gamma(V)+\frac{C_{\rm join}(d)}{k_0}Q_\gamma(V)\,,
 \qquad\text{where}\quad W_\lambda=[V]_{2^{-k_0}\lambda/4,4\lambda}\,.
\end{equation}
\end{proposition}

Comparisons between $\D_\gamma$ and $Q_\gamma$ pass to bounded compactly supported $V\geq0$ on $\R^d$ by periodization on cubes of side $R\to\infty$ and multiplication by $R^d$. Each energy $E_\ell(c_\ell(V))$ eventually agrees with its Euclidean value, and the small heights are dominated by a summable multiple of $\ell^q$.

For the pressure, compactly supported trial states give the lower limit. At every phase, Neumann bracketing at a fixed inner cube containing the support bounds the number of positive eigenvalues by the same finite $M$. Choose a smooth partition $\chi_R^2+\psi_R^2=1$ with $\chi_R=1$ on the inner cube, $\chi_R=0$ near the outer boundary and gradients of order $R^{-1}$. Under the isometry $u\mapsto(\chi_Ru,\psi_Ru)$, extending the first component by zero, the localization formula bounds the phase operator from above by the compression of $H_V\oplus0$ plus $K_1/R^2$, since the second component sees no potential. By the min--max principle, each positive eigenvalue is thus at most the corresponding Euclidean one plus $K_1/R^2$, padding the list with zeros. Summing the $\gamma$th powers gives the upper limit with error $O_V(M/R^2)$.

\subsection{Descent for exponents greater than one}

\begin{proof}[Proof of Theorem~\ref{thm:master_comp}]
We first show that $\tilde\gamma+(d-1)/2$ stays uniformly above two. It suffices to show this for the case $d=3$. On $\R^2$, consider the function $u(x)= (1+|x|^2)^{-2}$ and set $U=56 u^2/5$. A short computation gives $\|u\|_2^2=\pi/3$, $\|\nabla u\|_2^2=4\pi/5$, and $\|u\|_4^4=\pi/7$. Thus, we obtain the bound
$$
 |\lambda_1(U)|\geq\frac{\int_{\R^2}Uu^2\dd x-\|\nabla u\|_2^2}{\|u\|_2^2}
 =\frac{12}{5}>\frac{56}{25}=L^{\cl}_{1,2}\int_{\R^2}U^2\dd x\,.
$$
By continuity, the same test violates the semiclassical bound for some $b>1$. Such a $b$ can be found by testing $b=1+2^{-n}$ until the inequality $(12/5)^b>L^{\cl}_{b,2}\int_{\R^2}U^{b+1}\dd x$ is satisfied. By~\eqref{eq:shift}, sharpness in dimension two therefore requires $\tilde\gamma>b$.

Thus, $c_r$ in~\eqref{eq:trap_best} with  $r=\tilde\gamma+(d-1)/2$ is bounded from below by a positive constant. Lemma~\ref{lift} with $j=d-1$ and~\eqref{intrinsic} give $\D_{\tilde\gamma}\geq a_d Q_{\tilde\gamma}$ for some $a_d>0$. Choose $k_0$ large enough such that the error in~\eqref{eq:join} from joining is at most $a_d Q_\gamma(V)/2$. Then the ratio of the endpoints of each interval is fixed at $B=2^{k_0+4}$.

For periodic $I\leq V\leq BI$, only heights $1\leq\ell<B$ contribute. Thus, $Q_t$ either vanishes identically, in which case $\D_t$ does as well by~\eqref{eq:rough}, or it holds that $0\leq\partial_t\log Q_t\leq\log B$. In the latter case, there is a constant $K_1$ depending only on $d$ such that
\begin{equation}\label{eq:quotientvariation}
 \left|\frac{\mathrm d}{\mathrm d t}\frac{\D_t(V)}{Q_t(V)}\right|
 \leq K_1/\eta\qquad\text{for}\quad \gamma\leq t\leq\tilde\gamma\,.
\end{equation}
Indeed, differentiating the shift integral divided by $Q_t$ multiplies its integrand by $1/t+1/(t-1)+\log u-\partial_t\log Q_t$. This is justified by domination near zero by a multiple of $u^{\eta-1}(1+|\log u|)$. For $0<u\leq B$, the multiplier is bounded in absolute value by $K_{2,d}/\eta+(-\log u)_+$. With $z=(1+t)/2$, we have
$(-\log u)_+\dd\mu_t\lesssim \eta^{-1}\dd\mu_z$
since $\mathrm d\mu_t/\mathrm d\mu_z=(2t/z)u^{(t-1)/2}$ and $t-1\geq\eta$. Now apply~\eqref{eq:reversetrial} at $t$ and $z$, using $Q_z\leq Q_t$.

For each block in Proposition~\ref{join}, the dyadic scaling $bW_\lambda(\sqrt b\,\cdot)$ with $b=B/(4\lambda)$ preserves the quotient and puts the spectrum in $[1,B]$. Integrating~\eqref{eq:quotientvariation} gives $\D_\gamma(W_\lambda)\ge(a_d-K_1 s/\eta)Q_\gamma(W_\lambda)$ for $s=\tilde\gamma-\gamma$. Each $c_\ell(V)$ is preserved for $\ell/2\leq\lambda\leq 2^{k_0+2}\ell$ and constant otherwise. Counting these $k_0+4$ heights in~\eqref{eq:join} gives
$$
 \D_\gamma(V)\ge
 \left[\left(1+\frac4{k_0}\right)(a_d-K_1 s/\eta)-\frac{a_d}{2}\right]Q_\gamma(V)\,,
$$
also on $\R^d$ by periodization. If we apply \eqref{intrinsic} separately to the positive and negative terms, we obtain \eqref{eq:master}. In particular, there are computable $b_d>0$ and $s_d(\eta)>0$ such that
\begin{equation}\label{eq:away}
 \D_\gamma(V)\geq b_d Q_\gamma(V)
\end{equation} holds whenever $s\leq s_d(\eta)$.
\end{proof}

\section{Uniform descent by iteration}\label{sec:iteration}

The factor $1/\eta$ in~\eqref{eq:master} prevents us from iterating the preceding estimate with a fixed step-size until we reach one. To this end, we fix $1<\gamma\leq3/2$ and ask how the possible excess of the pressure over its semiclassical value decreases with the dimension. Each lift gives a positive line deficit. We use it to reduce the excess at fixed $\gamma$, then translate this reduction into a step in the exponent. Only at the end do we let $\gamma\downarrow1$. Throughout the iteration, $d\geq7$ and $V\geq0$ is a bounded, compactly supported matrix potential on $\R^d$.

\subsection{Deficits on subspaces}
For a $j$-dimensional subspace $E$ of $\R^d$, set $z=q-j/2$ with $q=\gamma+d/2$, and define
\begin{equation}\label{sliced}
 D_E(V)\coloneqq\int_{\R^d}\tr V(x)_+^q\dd x-
 \frac{1}{L^{\cl}_{z,j}}\int_{E^\perp}
 \Tr_{E}\big(V(x+\cdot)-P_E^2\big)_+^z\dd x\,.
\end{equation}
Here $P_E=-i\nabla_E$ and the trace includes the matrix indices. We use the notation
$$
 D_d=D_{\R^d}=\D_{\gamma,d}/L^{\cl}_{\gamma,d}\,,
 \qquad H_d=\fint_{\mathbb S^{d-1}}D_{\R e}\dd\sigma(e)\,,\qquad S_d=\int_{\mathrm{Gr}(d-6,d)}D_E\dd\nu(E)\,,
$$
where $\sigma$ is surface measure and $\nu$ is the normalized rotation-invariant measure on the Grassmannian $\mathrm{Gr}(d-6,d)$ of $(d-6)$-dimensional subspaces of $\R^d$. We also write $D_e$ for $D_{\R e}$ when $e$ is a unit vector. The exponent in $S_d$ is $\gamma+3$. The choice of codimension six ensures that this exponent is at least four, where the gradient coefficient in Lemma~\ref{nested} below is at most $2q$. It also gives $S_7=H_7$, since the slices in dimension seven are lines. For $j<d$ we have $z\geq3/2$, so $D_E\geq0$ by ordinary lifting. Measurability follows by rotating a fixed subspace and taking a supremum over a countable dense family of trial states.

\begin{lemma}
Suppose $D_d\ge-A S_d$ for all such potentials in dimension $d$, with $A\geq0$ independent of matrix size. Then
\begin{equation}\label{eq:keep}
 D_{d+1}\geq (1+A)H_{d+1}-A S_{d+1}\,.
\end{equation}
\end{lemma}
\begin{proof}
Fix a line $e$ in $\R^{d+1}$ and view $U(x)=V(x+\cdot)-P_e^2$ as a potential on $e^\perp$. We keep $q=\gamma+d/2$, so the spatial power in dimension $d+1$ is $q+1/2$. For $F\subset e^\perp$ of dimension $j=d$ or $d-6$, the two terms in~\eqref{sliced} for $U$ are the pressures on $e$ and $e\oplus F$, respectively. Since the kinetic energies add and $L^{\cl}_{q,1}L^{\cl}_{q-j/2,j}=L^{\cl}_{q-j/2,j+1}$, we obtain
\begin{equation}\label{subspaceidentity}
 D_F^{(d)}(U)/L^{\cl}_{q,1}
 =D_{e\oplus F}^{(d+1)}(V)-D_e^{(d+1)}(V)\,,
\end{equation}
where the superscript denotes the ambient dimension.

To justify this substitution, restrict the line form to increasing finite-dimensional subspaces exhausting a form core. The resulting matrices are nonpositive outside the projection of the support of $V$. The hypothesis applies since taking their positive parts only decreases $D_d+A S_d$ by form order. Both pressures increase to their limits by the variational principle on tensor product cores. Monotone convergence applies separately to the two terms, also under the subspace average. Ordinary lifting bounds the proper slice pressures, and the hypothesis then bounds the full pressure.

Apply~\eqref{subspaceidentity} to $D_d+A S_d\geq0$ and average over $e$. Choosing $F$ uniformly among the $(d-6)$-planes in $e^\perp$ makes $e\oplus F$ uniform among the $(d-5)$-planes by rotation invariance. The terms in $D_e$ give $(1+A)H_{d+1}$, proving~\eqref{eq:keep}.
\end{proof}

\subsection{A trial state with a prescribed density}
In Lemma~\ref{lift} the trial state determined the potential $W$. Here we prescribe the density first and construct the state. This gives the upper bound on the slice deficit $S_d$ that we need to compare it with the gain $H_d$ in~\eqref{eq:keep}.

\begin{lemma}\label{nested}
Let $k\geq1$, $r>3$, $q=r+k/2$, and $\beta=(q-1)/2$. For bounded matrices $V,W\geq0$ on $\R^k$ with $V$ of compact support and $W^\beta\in H^1(\R^k;\mathfrak S^2)$,
\begin{equation}\label{trialupper}
 \frac{\D_{r,k}(V)}{L^{\cl}_{r,k}}
 \leq (q-1)\|V^{q/2}-W^{q/2}\|_2^2+g_{r,q}\|\nabla W^\beta\|_2^2\,.
\end{equation}
Here $g_{r,q}\coloneqq q(r-2)(q-2)/((r-3)(q-1))$. In particular $g_{r,q}\leq2q$ for $r\geq4$.
\end{lemma}

\begin{proof}
Write $L=L^{\cl}_{r,k}$, $N(s)=L^{\cl}_{0,k}s^{k/2}$ and $\Pi_s=\id_{\{P^2<s\}}$. Use the multiplication operators $F_s$ and the states $G_t$ given by
\begin{equation}\label{nestedstate}
 F_s\coloneqq\sqrt{r-1}\,(W-sI)_+^{(r-2)/2}
 \qquad\text{and}\qquad
 G_t\coloneqq\int_t^\infty F_s\Pi_sF_s\dd s\,.
\end{equation}
For each momentum $\xi$, integration of $F_s^2$ from $|\xi|^2$ to infinity gives $(W-|\xi|^2)_+^{r-1}$. Hence, the plane wave representation gives
$$
 \rho_{G_0}=\int_0^\infty N(s)F_s^2\dd s=\frac qr L W^{q-1}\,.
$$
Indeed, $\Tr F_s\Pi_sF_s=\|\Pi_s F_s\|_{\mathfrak S^2}^2=N(s)\int\tr F_s^2$ by Plancherel, also with $F_s$ restricted to a measurable subset. Since $W^\beta$ is square integrable, positivity gives convergence in trace norm in~\eqref{nestedstate}.

The nested integration intervals allow us to estimate the trace power without assuming commutativity. For $p=r/(r-1)$, the bound $\Pi_s\leq I$ gives
$$
 G_t\leq\int_t^\infty F_s^2\dd s=(W-tI)_+^{r-1}\,,
 \qquad G_t^{p-1}\le(W-tI)_+\,,
$$
where the second inequality follows by writing $x^{p-1}$ as a positive multiple of $\int_0^\infty x(x+\lambda)^{-1}\lambda^{p-2}\dd\lambda$ and using order reversal under inversion. For $u>t$, convexity of the trace power gives
$$
 \Tr G_t^p-\Tr G_u^p
 \leq p\Tr G_t^{p-1}(G_t-G_u)
 \leq p\int_t^u N(s)\int_{\R^k}\tr (W-tI)_+ F_s^2\dd x\dd s\,.
$$
Sum over a partition of $[0,\|W\|_{\infty,\ope}]$ of mesh $h$. Since $0\leq (W-tI)_+-(W-sI)_+\leq hI$ on each interval, replacing $t$ by $s$ in the integrand costs at most $ph\Tr G_0$ in total. Letting $h\downarrow0$ and integrating first in $s$ at each momentum yields
$$
 \Tr G_0^p\leq \int_0^\infty N(s)\int_{\R^k}r\tr(W-sI)_+^{r-1}\dd x\dd s
 =L\int_{\R^k}\tr W^q\dd x\,.
$$

Differentiating $F_s(x)e^{i\xi\cdot x}$ gives, after integration on the momentum ball,
$$
 \Tr P^2G_0=\left(\frac qr-1\right)L\int_{\R^k}\tr W^q\dd x
 +\int_0^\infty N(s)\|\nabla F_s\|_2^2\dd s\,.
$$
Indeed, the cross term integrates to zero by symmetry and the first coefficient follows by integrating $|\xi|^2(W-|\xi|^2)_+^{r-1}$. To control the gradient, differentiate the scalar $F_s(v)$ with respect to $v^\beta$. For $v>0$, its squared norm in $L^2(N(s)\dd s)$ is finite since $r-4>-1$. The beta integral gives
$$
 \frac{(r-1)(r-2)^2}{(q-1)^2} L^{\cl}_{0,k}\,\mathrm B(k/2+1,r-3)
 =\frac{L}{r}g_{r,q}\,.
$$
Integrating the scalar derivative between any two values and using Minkowski's inequality gives the Lipschitz bound in $v^\beta$, also at zero. Apply~\eqref{eq:overlap} to difference quotients and pass to weak derivatives to bound the last integral by $(g_{r,q}L/r)\|\nabla W^\beta\|_2^2$.

Test~\eqref{eq:dual} with $G_0$, using spectral truncation of the state if needed. Apart from the gradient term, the resulting upper bound for the normalized deficit is
$$
 \int_{\R^k}\tr\big(V^q+(q-1)W^q-qVW^{q-1}\big)\dd x\,.
$$
This is at most $(q-1)\|V^{q/2}-W^{q/2}\|_2^2$ by~\eqref{eq:overlap} and
$(q-2)v^q+qvw^{q-1}\geq2(q-1)(vw)^{q/2}$ for $v,w\geq0$, by the weighted arithmetic-geometric mean inequality.
\end{proof}

\subsection{Comparison with the line deficit}

We compare the two averages through $R(V)$ from~\eqref{mincost}, the sum of the minimum costs of smoothing the pieces $b_\ell(V)$ separately. The minimizers give a single trial potential on all the slices. In the other direction, the Fourier multiplier of each minimum lets us average the one-dimensional estimates explicitly.

\begin{lemma}
There are computable universal constants $\sigma\in(0,1)$ and $M>0$ such that
\begin{equation}\label{compareplanes}
 S_d\leq\frac{d-1}\sigma H_d\,,\qquad d\geq7\,,
 \qquad\text{and}\qquad D_7\ge-M S_7\,.
\end{equation}
\end{lemma}
\begin{proof}
Recall that $W^\beta=(\sum_\ell A_\ell^2)^{1/2}$ in~\eqref{independent}, where $\beta=(q-1)/2$ and $A_\ell$ minimizes the $\ell$th term in~\eqref{mincost}. For each fixed $(d-6)$-plane, $W^\beta$ belongs to $H^1$ on almost every parallel slice by Fubini. Apply Lemma~\ref{nested} with $k=d-6$ and $r=\gamma+3$, and integrate over the remaining six variables. Since $r+k/2=q$ and $r\geq4$, both coefficients in~\eqref{trialupper} are bounded by $2q$. Thus~\eqref{independent} gives $S_d\lesssim q R(V)$.

For the converse comparison with $H_d$, the line exponent is $z=q-1/2\geq4$. Repeat the proof of Lemma~\ref{lift} on the line, using~\eqref{field} directly with $k=1$ in place of~\eqref{eq:prod_bound}. The full gradient coefficient is now $zc_z$, since there is only one direction. Substituting $\rho=(q/z)L^{\cl}_{z,1} Z^{q-1}$ and using the uniform lower bound $c_z\geq c>0$ from~\eqref{eq:trap_best} gives
\begin{equation}\label{linecost}
 \frac{\D_{z,1}(V)}{L^{\cl}_{z,1}}
 \geq\inf_{Z\geq0}\left(\|V^{q/2}-Z^{q/2}\|_2^2+
 cq\|\partial_e Z^\beta\|_2^2\right).
\end{equation}
Here the norms are on the line and it suffices to take the $Z$ obtained from smooth finite-rank trial states of compact support.

On each line consider~\eqref{mincost} with $\|\nabla A\|_2^2$ replaced by $q\|\partial_e A\|_2^2$. Test its minima with $A=b_\ell(Z)$. By~\eqref{eq:bandlip} with $j=1$ for the approximation and $j=0$ for the derivative, the sum of the minima is bounded by a universal multiple of the left side of~\eqref{linecost}. This comparison precedes integration over the parallel lines, so no measurable selection of trial states is needed.

After integration over parallel lines, the multiplier of the minimum is $\ell X/(\ell+X)$ with $X=q|\xi\cdot e|^2$. The factor $q$ compensates for averaging a single derivative over directions. Indeed, writing $\langle\cdot\rangle$ for the spherical mean, we have $\langle X\rangle=q|\xi|^2/d$ and $\langle X^2\rangle=3q^2|\xi|^4/(d(d+2))$. For $\xi\neq0$, the Cauchy--Schwarz inequality gives
$$
 \left\langle\frac{X}{\ell+X}\right\rangle
 \geq\frac{\langle X\rangle^2}{\ell\langle X\rangle+\langle X^2\rangle}
 =\frac{|\xi|^2}{(d/q)\ell+3d|\xi|^2/(d+2)}
 \geq\frac13\frac{|\xi|^2}{\ell+|\xi|^2}\,.
$$
The Plancherel identity and summation give $R(V)\lesssim H_d$. Hence
$$
 S_d\lesssim q R(V)\lesssim (d-1)H_d\,,
$$
since $q=\gamma+d/2\leq d-1$ for $d\geq7$. Choosing $\sigma>0$ sufficiently small gives the first assertion.

In dimension seven the slices are lines, so $H_7=S_7$. Thus~\eqref{eq:rough} and the comparison $Q_\gamma(V)\lesssim R(V)$ from Subsection~\ref{sec:cal} give $|D_7|\lesssim R(V)\lesssim S_7$ uniformly in $\gamma$. This gives the second assertion for some universal $M$.
\end{proof}

\subsection{From the deficit to the exponent}\label{sec:gainstep}

To compensate for the factor $d-1$ in~\eqref{compareplanes}, let $m_d(\gamma)$ be the least $m\geq0$ such that
\begin{equation}\label{excess}
 D_d\geq\left(1-\left(1+\frac md\right)^\sigma\right)S_d
\end{equation}
for all $V$ and all matrix sizes. The admissible set is closed by intersection over all tests. We set $m_d(\gamma)=\infty$ if it is empty. By Section~\ref{sec:prelim}, $m_d(\gamma)=0$ is equivalent to sharpness. By~\eqref{compareplanes}, $m_7(\gamma)\leq M_0$ once $M_0$ is chosen so that $(1+M_0/7)^\sigma\geq1+M$.

\begin{proposition}[Quantitative descent]\label{prop:forward}
For every $d\geq7$ we have
\begin{equation}\label{harmonic}
 m_{d+1}(\gamma)\le(m_d(\gamma)-1)_+
 \,,\qquad 1<\gamma\leq3/2\,.
\end{equation}
Consequently, if $h>0$, $1\leq\tilde\gamma\leq3/2$, and
\begin{equation}\label{profile}
 h m_d(\gamma)\le(\tilde\gamma-\gamma)_+
 \,,\qquad 1<\gamma\leq3/2\,,
\end{equation}
then~\eqref{profile} holds with $d+1$ and $\max(1,\tilde\gamma-h)$ in place of $d$ and $\tilde\gamma$.
\end{proposition}

\begin{proof}
Suppose~\eqref{excess} holds with $m\geq0$. By~\eqref{eq:keep} and~\eqref{compareplanes},
$$
 D_{d+1}\geq\left(1-\left(1+\frac md\right)^\sigma
                    \left(1-\frac{\sigma}{d}\right)\right)S_{d+1}\,.
$$
By convexity of $t\mapsto(1+t)^{-\sigma}$, its tangent at zero gives $1-\sigma/d\le(1+1/d)^{-\sigma}$. Therefore, the product in parentheses is at most
$((d+m)/(d+1))^\sigma=(1+(m-1)/(d+1))^\sigma$.
Since $S_{d+1}\geq0$, we may replace $m-1$ by $(m-1)_+$. Induction from $m_7(\gamma)\leq M_0$ gives finiteness and~\eqref{harmonic}. Multiplication by $h$ yields the last assertion since $((\tilde\gamma-\gamma)_+-h)_+=(\max(1,\tilde\gamma-h)-\gamma)_+$ for $\gamma>1$.
\end{proof}

The two conclusions of Proposition~\ref{prop:forward} serve different purposes. The decrease at a fixed exponent in~\eqref{harmonic} reduces Theorem~\ref{thm:uniform} to finitely many dimensions. The simultaneous bound~\eqref{profile} will give the computable step in Theorem~\ref{thm:computabledescent}.

\begin{proof}[Proof of Theorem~\ref{thm:uniform}]
First consider $1<\gamma\leq\tilde\gamma\leq3/2$. If sharpness at $(\tilde\gamma,d)$ fails to propagate to $(\gamma,d+1)$ and $d\geq7$, then $m_{d+1}(\gamma)>0$. Reading~\eqref{harmonic} backwards gives $d-6<m_7(\gamma)\leq M_0$. Thus only finitely many dimensions can occur.

For each $2\leq d<7+M_0$, let $t_d$ be the infimum of the sharp exponents in $(1,3/2]$. If $t_d=1$, every $\gamma>1$ in this interval is sharp by~\eqref{eq:shift}, and ordinary lifting applies. Otherwise set $\eta=(t_d-1)/2$ and $\delta_d=\min\{\eta,s_{d+1}(\eta)\}$. If $\tilde\gamma-\gamma\leq\delta_d$, then $\gamma\geq t_d-\eta=1+\eta$, so~\eqref{eq:away} gives sharpness in dimension $d+1$.

Take $\delta$ to be the minimum of $1/2$ and these finitely many $\delta_d$. For a sharp input $\tilde\gamma$, we have proved sharpness at every target $\gamma>1$ between $\tilde\gamma-\delta$ and $\tilde\gamma$. If $\tilde\gamma-\delta\leq1<\tilde\gamma$, let $\gamma\downarrow1$. The inequality passes to the limit on finite orthonormal tests for bounded compactly supported matrix potentials, and Section~\ref{sec:prelim} gives the operator-valued result. An input already sharp at one lifts directly.
\end{proof}

Iterating Theorem~\ref{thm:uniform} from $(3/2,2)$ reaches $\gamma=1$ after at most $\lceil1/(2\delta)\rceil$ lifts. Since $\delta$ depends on the unknown thresholds $t_d$, we next use~\eqref{profile} to obtain a computable step.

\subsection{Deduction of the main results}\label{sec:high}

\begin{proof}[Proof of Theorems~\ref{thm:main}, \ref{intro:stability} and~\ref{thm:computabledescent}]
The upper bound in~\eqref{eq:comp} follows from~\eqref{eq:rough} and~\eqref{intrinsic} without any sharpness assumption. For the lower bound we now have two starting dimensions.

In dimension three,  set \begin{equation*}
\varepsilon\coloneqq\min\{1/4,s_3 (1/4) \}\,.
\end{equation*} Sharpness at $3/2$ in dimension two and~\eqref{eq:away} with $\eta=1/4$ give $\D_\gamma\geq b_3 Q_\gamma$ for $3/2-\varepsilon\leq\gamma\leq3/2$. This gives the required remainder by~\eqref{intrinsic} and operator-valued sharpness by Section~\ref{sec:prelim}. For $d\geq4$, apply Lemma~\ref{lift} with $j=3$. The coefficient in~\eqref{liftI} is bounded below uniformly since $1-3/d\geq1/4$ and $r\geq11/4$.

To allow for the five lifts from dimension two to dimension seven, set
\begin{equation*}h\coloneqq\frac{\varepsilon}{M_0  +5} \qquad\text{and}\qquad \gamma_d\coloneqq\max\{1,3/2-(d-2)h\}\,. \end{equation*} For $3\leq d\leq7$, the exponents $\gamma_d$ lie in the first range. Moreover,~\eqref{profile} holds in dimension seven with $\tilde\gamma=\gamma_7$. Indeed, $m_7(\gamma)=0$ for $\gamma\geq3/2-\varepsilon$, while for $1<\gamma<3/2-\varepsilon$ we have
$$
 h m_7(\gamma)\leq hM_0=\varepsilon-5h\leq\gamma_7-\gamma\,.
$$
Proposition~\ref{prop:forward} propagates~\eqref{profile} from $\gamma_d$ to $\gamma_{d+1}$. Thus $m_d(\gamma)=0$ whenever $d\geq7$, $\gamma>1$ and $\gamma\geq\gamma_d$ in the stated range. With
\begin{equation*} N\coloneqq 2+ \left\lceil\frac{1}{2h}\right\rceil \qquad
\text{and}\qquad d_0\coloneqq N+1\,,\end{equation*} we have $\gamma_N=1$. Passing to the limit from above as in the proof of Theorem~\ref{thm:uniform} gives sharpness at one for every $d\geq N$. Together with the starting inequality in dimension two, this proves Theorem~\ref{thm:computabledescent}.

For $d\geq d_0$, one further lift from $j=N$ in Lemma~\ref{lift} gives the positive remainder throughout $1\leq\gamma\leq3/2$, since $1-N/d\geq1/(N+1)$. This proves~\eqref{eq:comp} in both ranges.

In both ranges,~\eqref{intrinsic} gives $\D_\gamma\geq c_d Q_\gamma$ with $c_d>0$ for $\gamma\leq3/2$. This bound extends to admissible operator-valued potentials on $\R^d$ by Section~\ref{sec:prelim}. Equality forces each $ c_\ell(V)$ to be translation invariant. On the torus this makes $V=\sum_\ell\ell c_\ell(V)$ constant, and conversely constant potentials give equality by the free pressure formula. On $\R^d$ the $c_\ell(V)$ are square integrable, so they vanish.

For $\gamma>3/2$, apply~\eqref{eq:shift} at $3/2$ and use form order to replace $V-uI$ by $(V-uI)_+$. For nonzero $V$ the latter is nonzero on an interval of shifts, giving strict inequality. The semiclassical asymptotics in the introduction give optimality in every case.
\end{proof}

\noindent To see that $C_d\geq q-1$, take $V_n(x)=f(nx_1)$ on the unit cube, where $n\in\mathbb N$ and $f$ is the one-periodic extension of $\mathbbm 1_{[0,\theta)}$, $0<\theta<1$. The trial $W=\theta^{2/q}$ gives $I_\gamma(V_n)\leq L^{\cl}_{\gamma,d}\theta(1-\theta)$. The pressure converges to $L^{\cl}_{\gamma,d}\theta^q$ since integration by parts with a bounded periodic primitive of $f-\theta$ bounds the form of $V_n-\theta$ by $O(n^{-1})(1-\Delta)$ in absolute value at every phase. Thus,~\eqref{eq:comp} gives $C_d\ge(1-\theta^{q-1})/(1-\theta)\to q-1$ as $\theta\uparrow1$. For the Euclidean bound, first restrict $V_n$ to $(0,R)^d$ with $R$ an integer and cut off $W^{(q-1)/2}$ in a unit boundary layer. Neumann bracketing gives the same upper estimate on the pressure per unit volume by first letting $R\to\infty$ and then $n\to\infty$, since the primitive can be chosen to vanish at the endpoints and the cutoff costs $O(R^{d-1})$.

\begin{corollary}\label{cor:uniform}
For some universal $b,\delta_*>0$, if $d\geq2$, $1\leq\gamma\leq\tilde\gamma\leq3/2$, $\tilde\gamma-\gamma\leq\delta_*$ and $L^{\ope}_{\tilde\gamma,d}=L^{\cl}_{\tilde\gamma,d}$, then $\D_{\gamma,d+1}(V)\geq b I_{\gamma,d+1}(V)$ for bounded nonnegative matrix potentials of compact support on $\R^{d+1}$ or defined on a torus.
\end{corollary}
\begin{proof}
Theorem~\ref{intro:stability} covers $d+1\geq d_0$. In each remaining dimension, define $t_d$ and, when $t_d>1$, $\delta_d$ as in the proof of Theorem~\ref{thm:uniform}. For $t_d>1$, use~\eqref{eq:away} and~\eqref{intrinsic} with width $\delta_d$. If $t_d=1$, sharpness at one follows by closedness and the planar test in the proof of Theorem~\ref{thm:master_comp} gives $d\geq3$. Thus~\eqref{eq:shift} and Lemma~\ref{lift} with $j=d$ give a positive remainder throughout the interval. Take the minima of the finitely many positive coefficients and widths, allowing width $1/2$ in the unrestricted cases.
\end{proof}

\begin{proof}[Lower bound in Theorem~\ref{thm:kinetic}]
For smooth compactly supported finite-component orthonormal functions $\psi_i$, let $\Gamma$ be the projection onto their span. Apply~\eqref{initial} with $\gamma=1$, $N\leq j<d$, and $V=W$. Sharpness in dimension $j$ follows by ordinary lifting from $N$. Since $qL^{\cl}_{1,d} W^{q-1}=\rho$ and $c_{1+j/2}=(1-2/j)/3$, we get
\begin{equation*}
 \sum_i\|\nabla\psi_i\|_2^2\geq \frac d{d+2}\left(\frac{(2\pi)^d}{\omega_d}\right)^{2/d}  \int\tr\rho(x)^{1+2/d}\dd x+\frac{d-j}{3d}\left(1-\frac2j\right)\|\nabla\sqrt\rho\|_2^2\,.
\end{equation*}
For $d\geq d_0^2/2$ take $j=\lceil\sqrt{2d}\rceil$. The resulting coefficient $k_d$ satisfies
\begin{equation*}
 0\leq\frac13-k_d=\frac13\left(\frac jd+\frac2j-\frac2d\right)\leq\frac23\sqrt{\frac2d}\,.
\end{equation*}
For $d_0\leq d<d_0^2/2$ take $j=N$. The coefficients on this finite set are strictly positive. To pass to functions taking values in a separable Hilbert space, approximate the family in $H^1(\R^d;\mathcal H)$ by smooth compactly supported finite-component functions and orthonormalize by their Gram matrix. Along a subsequence the densities converge pointwise in trace norm. Their square roots converge in Hilbert--Schmidt norm pointwise by continuity on operators of rank at most twice the family size. The uniform $L^2$ bound and weak lower semicontinuity then give the gradient term, and Fatou's lemma gives the classical term.

For a countably infinite orthonormal family, apply the inequality to the first $n$ functions and denote the corresponding density by $\rho_n$. Set $s=1+2/d$. By monotone convergence and the preceding estimate, $g\coloneqq\sup_n\mathrm{tr}\,\rho_n^s$ is integrable. Since $0\leq\rho_n\leq g^{1/s}I$, the operators $\rho_n$ increase strongly to $\rho$ almost everywhere. By continuous functional calculus, $\sqrt{\rho_n}$ converges strongly to $\sqrt{\rho}$ almost everywhere and, by dominated convergence, also in $L^1_{\mathrm{loc}}(\mathbb R^d)$ against finite-rank test functions. Moreover, the gradients $\nabla\sqrt{\rho_n}$ are uniformly bounded in $L^2(\mathbb R^d;\mathfrak S^2(\mathcal H))$. Thus, weak lower semicontinuity of the gradient term and Fatou's lemma for the classical term imply \eqref{eq:kinetic}.
\end{proof}

\begin{proof}[Upper bound in Theorem~\ref{thm:kinetic}]
Fix $d\geq d_0$, so $d\geq4$. Suppose~\eqref{eq:kinetic} holds for scalar functions with coefficient $c>0$. Set $a=d/2$, $q=a+1$, $L=L^{\cl}_{1,d}$. For smooth positive periodic scalar functions $V,D$, we claim
\begin{equation}\label{eq:per_dual}
 \tau(V-P^2)_+\leq L\ave{\left(V+c\,\frac{\Delta D}{D}\right)_+^q}\,.
\end{equation}
Indeed, for the density of a smooth compactly supported orthonormal family, expansion of the square and integration by parts give
$$
 0\leq\int D(x)^2\left |\nabla\left(\frac{\sqrt\rho}{D}\right)(x)\right|^2\dd x
 =\int|\nabla\sqrt{\rho(x)}|^2\dd x+\int\frac{\Delta D(x)}{D(x)}\rho(x)\dd x\,.
$$
Apply~\eqref{eq:kinetic} in a Dirichlet cube and optimize pointwise in $\rho\geq0$. This gives the integrated right side as an upper bound on the Dirichlet pressure. The smooth families suffice by form density. Now use the trial state $\zeta\id_{\{V-P^2>0\}}\zeta$ of Subsection~\ref{sec:periodic} with $\zeta$ supported inside the cube. Divide by the volume and let the cube expand to obtain~\eqref{eq:per_dual}.

Take $f(x)=\cos(kx_1)$, $k>0$, and $V=1+t f$. Integrating the $d-1$ free momenta gives the one-dimensional power $r=1+(d-1)/2$. For fixed $k$ we have
\begin{align}
 \tau(V-P^2)_+&=L\left(1+\frac12q a\,t^2\ave{f^2}m_a(k)\right)+o(t^2)\,,\label{response}\\
 m_a(k)&\coloneqq\int_0^1(1-u(1-u)k^2)_+^{a-1}\dd u\,.\notag
\end{align}
To see this, differentiate the one-dimensional trace twice in the plane wave basis. For a Fourier mode of frequency $k$ the weight is the divided difference of $r x_+^{r-1}$ at $1-\xi^2$ and $1-(\xi+k)^2$. Integrating its derivative along the segment and translating $\xi$ by $uk$ gives an integral of $(1-u(1-u)k^2-\xi^2)_+^{r-2}$. Its exponent after integration is $r-3/2=a-1$. The normalization is fixed by the constant mode, whose pressure at height $v$ is $Lv^q$.

To justify this calculation, fix a phase and consider the corresponding one-dimensional operator. Isolate the nonnegative levels and a neighborhood of zero by a contour crossing the negative real axis in the resolvent set. This separates a finite cluster locally in phase and $t$. Differentiating its projection as in~\eqref{eq:phase_id} accounts for the couplings to the complement. On the cluster the power is $C^2$ since $r>2$, and the divided differences are bounded on the upper bounded spectrum. At least one index in each nonzero summand belongs to the cluster, so square summability of the Fourier coefficients suffices. A finite cover of the phase circle justifies the averaged expansion.

Choose $D=V^{a/2}$, which is proportional to the square root of the optimizing density for $V$. This choice makes $V^{q-1}=D^2$, so the term linear in $\Delta D$ integrates to a gradient cost. Indeed, $\Delta D=O(|t|k^2)$ uniformly for $0<k\leq1$ and $|t|\leq1/2$. Taylor expansion in~\eqref{eq:per_dual} gives
$$
 L^{-1}\tau(V-P^2)_+\leq \ave{V^q}-cq\ave{|\nabla D|^2}+O(t^2k^4)\,.
$$
Since $\ave{|\nabla f|^2}=k^2\ave{f^2}$, we have
$\ave{|\nabla D|^2}=(a^2/4)t^2 k^2\ave{f^2}+o(t^2)$.
Comparing with~\eqref{response} and letting $t\to0$ at fixed $k$ gives
$$
 m_a(k)\leq 1-\frac{ca}{2}k^2+O(k^4)\,.
$$
Since $m_a(k)=1-(a-1)k^2/6+O(k^4)$, letting $k\downarrow0$ yields $c\le(a-1)/(3a)$. This proves the claimed upper bound.
\end{proof}

\section{A local comparison in momentum space}\label{sec:model}

We return to the two estimates used in Section~\ref{sec:finish}. By~\eqref{mu}, Proposition~\ref{prop:shiftcomparison} requires control of the pressure at exponent one after a shift. Proposition~\ref{join} also requires control of the cost of splitting the maximizing projection in momentum space. Both depend on how the spectral projection changes at zero.

Here $d$ is a fixed dimension. A plane wave of momentum~$p$ changes its occupation when a potential eigenvalue passes through~$|p|^2$. To compare the occupations uniformly at this crossing, we use a dispersion with a preferred direction. On a ball of radius~$\epsilon$ about~$p_0\neq0$, extend~$|p|^2$ by
\begin{equation*}
 h(p)\coloneqq 2p_0\cdot p-|p_0|^2+B(p)
 \qquad \text{with}\quad B(p)\coloneqq\epsilon^2 g\left(\frac{p-p_0}{\epsilon}\right).
\end{equation*}
Set $a=2|p_0|$ and $e=p_0/|p_0|$.
Here $g$ is real, smooth, compactly supported, and equal to~$|p|^2$ on the unit ball. The affine part translates functions at speed~$a$. We choose~$\epsilon$ so small that~$\partial_e h\geq a/2$ and~$\int |e\cdot z|\,|\check B(z)|\dd z<a/4$, possible since this integral is~$O(\epsilon)$.

\subsection{Local spectral measures}
Let~$M$ be a Hermitian matrix-valued function and~$v$ a constant Hermitian matrix with~$|M|_{\ope},|v|_{\ope}\leq8$. Write
\begin{gather*}
 A\coloneqq M-h(P) \qquad \text{and}\qquad A_v\coloneqq v-h(P)\,,\\
 w_v(x)^2\coloneqq\int_{\R^d}\langle z\rangle^{-d-4}|M(x+z)-v|_2^2\dd z\,,
\end{gather*}
where~$\langle z\rangle=(1+|z|^2)^{1/2}$. Set~$w(x)=w_{M(x)}(x)$. By~\eqref{translation}, $\int w(x)^2\dd x\lesssim_d \mathcal E_1(M)$, also for means. A \emph{packet}~$J_x$ is the map~$u\mapsto J(\cdot-x)u$ for a scalar Schwartz function with smooth compactly supported Fourier transform. In $\lesssim_{d,h}$ we suppress the dependence on the fixed packets. The constants grow at most polynomially in finitely many of their Schwartz seminorms. They are independent of matrix size. We denote the trace norm by~$|\cdot|_1$ and set~$\|Y\|_{x,N}=\|\langle\cdot-x\rangle^N Y\|_{\mathfrak S^2}$ for a column or a collection of columns.

We will usually take $v=M(x)$, so that $w_v(x)$ measures the variation of $M$ near the packet center. For short spectral intervals, we need a bound proportional to their length. For the pressure we need a different gain, namely a quadratic error after averaging. We therefore isolate the linear term in~\eqref{eq:two} and record its symmetry in~\eqref{eq:even}.

\begin{lemma}\label{lem:local}
Set $N=2(d+10)$. Let $I$ be an interval, $Y$ a family of columns with $\|Y\|_{x,N}<\infty$ and $J_x,K_x$ packets. In formulas involving $Y^*$ and $J_x$, we assume that $Y$ and $J_x$ have the same number of columns. There is a common constant $C_{\rm loc}$ with the dependence specified above such that
\begin{align}
 \|\id_I(A)Y\|_{\mathfrak S^2}^2&\leq C_{\rm loc}|I|\|Y\|_{x,N}^2\,,\label{eq:restriction}\\
 |\tr Y^*(\id_I(A)-\id_I(A_v))J_x|&\leq C_{\rm loc}|I|\|Y\|_{x,N}w_v(x)\,.\label{eq:sharpfreeze}
\end{align}
For $\Phi(t)=\id_{\{t>0\}}$ or $t_+$ we have
\begin{align}
 |\tr Y^*(\Phi(A)-\Phi(A_v))J_x|&\leq C_{\rm loc}\|Y\|_{x,N}w_v(x)\,,\label{eq:one}\\
 K_x^*(\Phi(A)-\Phi(A_v))J_x&=\mathcal L_v(M-v)+\mathcal R_v\,,\qquad
 |\mathcal R_v|_1\leq C_{\rm loc}w_v(x)^2\,.\label{eq:two}
\end{align}
The first term in~\eqref{eq:two} is linear. For real Fourier symbols and a Hermitian matrix~$B$ commuting with~$v$,
\begin{equation}\label{eq:even}
 \mathrm{Re}\tr B\mathcal L_v(M-v)=\int_{\R^d}\tr B\,b(v,z)(M(x+z)-v)\dd z\,,
\end{equation}
where the scalar kernel~$b(t,z)$ is real, even in~$z$, and~$|b|+|\partial_t b|\leq C_{\rm loc}\langle z\rangle^{-d-4}$ on~$|t|\leq8$.
\end{lemma}

\begin{proof}
We use the same time evolution for the short spectral intervals and for the discontinuous occupation. Set~$W=M-v$, $U(t)=e^{itA}$ and~$U_v(t)=e^{itA_v}$. For time convolution~$(F*G)(t)=\int_0^t F(t-r)G(r)\dd r$, Duhamel's formula at the two ends gives
\begin{equation}\label{eq:res}
 U-U_v=iU*(WU_v)\,,\qquad
 U-U_v-iU_v*(WU_v)=-U_v*(WU)*(WU_v)\,.
\end{equation}
In the last term both copies of~$W$ meet a free packet.

Each insertion of $W$ will give one factor $w_v(x)$, and each time integration will cost a factor $|t|$. With~$a_m(t)=|t|^m(1+|t|)^{-6}$, we claim that
\begin{align*}
 |\tr Y^*U(t)Y|&\lesssim_{d,h} a_0(t)\|Y\|_{x,N}^2\,,\\
 |\tr Y^*(U-U_v)(t)J_x|&\lesssim_{d,h} a_1(t)\|Y\|_{x,N}w_v(x)\,,\\
 |K_x^*(U-U_v-iU_v*(WU_v))(t)J_x|_1&\lesssim_{d,h} a_2(t)w_v(x)^2\,.
\end{align*}
The second estimate holds also for the linear term alone.

The key observation is that the potential commutes with every scalar weight. We move a decreasing weight at half the speed of the affine evolution. This separates the incoming and outgoing packets even though $M$ need not be smooth.

Set~$j=d+6$, $m_0=j+4$, $N=2m_0$, and~$c=a/2$. For a large fixed~$L$ define
\begin{equation*}
 w_0(s)\coloneqq\left(\sqrt{1+\left(\frac{s}{L}\right)^2}+\frac{s}{L}\right)^{-m_0}\qquad \text{and}\qquad
 D(s)=-(w_0^2)'(s)=\frac{2m_0 w_0(s)^2}{\sqrt{L^2+s^2}}\,.
\end{equation*}
Write~$X=e\cdot(\,\cdot-x)$ for the position coordinate. For every real~$b$ and~$r\geq0$, we have
\begin{equation}\label{eq:moving}
 \|w_0(X-cr+b)U(r)F\|_2\leq \|w_0(X+b)F\|_2\,.
\end{equation}
Indeed, for~$s=X-cr+b$, differentiating the squared norm gives the expectation of~$-(a-c)D(s)$ plus the commutator with~$B(P)$, since~$M$ commutes with the weight. The kernel of the commutator, after dividing by~$\sqrt D$ at both ends, has absolute value bounded by
$$
 |\check B(z)|\,|e\cdot z|\,\left(1+\frac{|e\cdot z|}{L}\right)^{4m_0+2}\,.
$$
To see this, note that $|(\log D)'(s)|\leq (2m_0+1)/\sqrt{L^2+s^2}$. On an interval of length $u=|e\cdot z|$, the integral of $1/\sqrt{L^2+s^2}$ is largest on the centered interval, where it equals $2\operatorname{arsinh}(u/(2L))\leq2\log(1+u/L)$. Hence the ratio of any two values of $D$ is at most $(1+u/L)^{4m_0+2}$. Integrating $D$ between the endpoints gives the kernel bound. Its integral is less than $a/2$ for large $L$, so the derivative is nonpositive. For rigor, first replace~$w_0^2$ by~$Rw_0^2/(R+w_0^2)$ for~$R>0$. Its difference at two points divided by the geometric mean of the corresponding negative derivatives is unchanged. The bounded weight preserves the domain of the directional derivative, which is the domain of~$A$. Density and monotone convergence give~\eqref{eq:moving}.

For a total time $t>0$, center the moving weight at $x$ halfway through the evolution. Thus $\omega_r=w_0(X-cr+ct/2)$. Applying~\eqref{eq:moving} on $[r,s]\subset[0,t]$ and using the Cauchy--Schwarz inequality gives
$$
 |(G,U(s-r)F)|\leq\|\omega_s^{-1}G\|_2\|\omega_r F\|_2\,.
$$
At the incoming end, $w_0(X+ct/2)\lesssim_{d,h} (1+t)^{-m_0}\langle X\rangle^N$. At the outgoing end the reciprocal has the same bound, by reflection. For a free packet and~$0\leq r\leq t$, we claim
$$
 |(\omega_r U_v(r)J_x)(x+z)|_{\ope}\lesssim_{d,h} (1+t)^{j-m_0}\langle z\rangle^{-j}\,.
$$
Indeed, remove the constant unitary~$e^{irv}$. For~$|\alpha|\leq j$ and~$|\beta|\leq d+1$, the function~$z^\alpha P^\beta e^{-irh(P)}J$ is the free evolution of a sum of fixed packets with coefficients bounded by~$K_{1}(1+t)^j$, by Fourier differentiation. Apply~\eqref{eq:moving} to these packets. All derivatives of the weight of the required orders are bounded by constants times the weight, so Sobolev embedding gives the assertion. Reversing time and direction gives the same estimate with~$\omega_{t-r}^{-1}$ for~$U_v(-r)K_x$.

We can now read off all three time bounds from~\eqref{eq:res}. Each end is either $Y$, with weighted norm at most $K_{2}(1+t)^{-m_0}\|Y\|_{x,N}$, or a free packet multiplied by $W$, with weighted Hilbert--Schmidt norm at most $K_{3}(1+t)^{-4}w_v(x)$ since $j-m_0=-4$ and $2j\geq d+4$. The estimate on $[r,s]$ bounds the middle evolution by the product of these norms, also in trace norm by the Hilbert--Schmidt inequality. With $m=0,1,2$ insertions, integrating over the time simplex multiplies $(1+t)^{-8}$ by $t^m/m!$, as required. For $t<0$, reverse the direction.

Fourier inversion of the first two integrable time bounds gives bounded densities for the two spectral measures in~\eqref{eq:restriction} and~\eqref{eq:sharpfreeze}. Integrating over $I$ proves both estimates. Weighted vectors are dense, so there are no atoms.

To pass from intervals to the positive half-line, write $P_+=\id_{\{A>0\}}$ and $P_{+,v}=\id_{\{A_v>0\}}$. In the preceding pairings,
$$
 P_+-P_{+,v}=\frac1{2\pi}\int_\R \frac{U(t)-U_v(t)}{it}\dd t\,.
$$
Inserting $e^{-\varepsilon |t|}$ gives the difference of the functions $\pi^{-1}\arctan(\,\cdot/\varepsilon)$. Absence of atoms and the integrable bounds $a_m(t)/|t|$ for $m=1,2$ give~\eqref{eq:one} and~\eqref{eq:two} for the projections. On packets, $A_+-(A_v)_+=(P_+-P_{+,v})A_v+P_{+,v}W+(P_+-P_{+,v})W\,.$
In the first term $A_vJ_x$ is a sum of packets with bounded right multipliers, which can be moved to $Y$ by cyclicity. For~\eqref{eq:one} combine the last two terms and use $\|WJ_x\|_{\mathfrak S^2}\lesssim_{d,h} w_v(x)$. For~\eqref{eq:two} the middle term is linear. In the last term apply the adjoint projection estimate~\eqref{eq:one} with $Y=WJ_x B$, $|B|_{\ope}\leq1$. Its weighted norm is of order $O(w_v(x))$ by rapid decay, so trace norm duality gives the quadratic bound.

Finally, diagonalize $B$ and $v$ together in~\eqref{eq:even}. At an eigenvalue~$\lambda$, Duhamel's formula and the substitution of~$rt$ for the inner time cancel the divisor~$it$. The linear projection kernel is an integral over~$0\leq r\leq1$ and~$t\in\R$ of two free Fourier integrals. Up to the Fourier normalization, its integrand in momenta~$p,q$ is
$$
 \overline{\widehat K(p)}\widehat J(q)e^{i(q-p)\cdot z}
 e^{it(\lambda-(1-r)h(p)-rh(q))}\,.
$$
The two free factors at the insertion point carry reciprocal weights by the preceding estimate. Their product is bounded by~$K_{4}(1+|t|)^{-8}\langle z\rangle^{-2j}$, which also allows one derivative in~$\lambda$ under the time integral. Replacing~$(z,t)$ by~$(-z,-t)$ conjugates the integrand for real symbols. For the positive part the additional linear term~$P_{+,v}W$ has one Schwartz factor, and the other free integral and its~$\lambda$ derivative are bounded by the monotone change of variable along~$e$. Its real part is even as well. This proves~\eqref{eq:even}.
\end{proof}

For periodic $M,B$, average~\eqref{eq:even} over a common period cell with $v=M(x)$. Interchanging $x$ and $x+z$ replaces $B(x)b(M(x),z)$ by half its difference at the two points. If $B$ is a bounded Lipschitz function of $M$, then~\eqref{eq:overlap} and~\eqref{translation} bound the result by $K_{5}\mathcal E_1(M)$. For a Hermitian contraction matrix-valued function $B$ commuting with $M$ the same argument gives $K_{6}(\mathcal E_1(M)+\mathcal E_1(B))$.

\section{Spectral comparison in a fixed dimension}\label{sec:packets}

We return to bounded periodic potentials in dimension $d\geq3$ and put $a=d/2$. Recall that $\tau$ is the trace per unit volume and $\|K\|_{2,\tau}^2=\tau K^*K$ as in~\eqref{eq:columns}. We prove~\eqref{eq:reversetrial} together with the estimate on momentum cuts needed for~\eqref{eq:join}. In this section and the next, $\lesssim_d$ includes dependence on the fixed cutoffs chosen in dimension $d$. They are independent of rank and period.

Choose a smooth real function $\omega$ equal to zero up to $1$ and to $\pi/2$ from $2$ onwards. For dyadic heights $l$ set $u_l=\cos\omega(P^2/l)$ and $v_l=\sin\omega(P^2/l)$. Since the multipliers commute with $P^2$, splitting a state in momentum space changes only its potential energy. For a partition of unity in squares $X=(X_i)$ of real momentum multipliers, we write this change in terms of
$R_X(V)=V-\sum_iX_iVX_i=\frac12\sum_i[X_i,[X_i,V]]$, using $\sum_iX_i^2=I$. The sum of the $X_iVX_i$ converges strongly by monotonicity for $V\geq0$ and by decomposition for a bounded Hermitian matrix-valued function $V$. Write $R_l$ for the pair $(u_l,v_l)$. The corresponding carr\'e du champ operator is $\mathfrak c_{-R_X}(B)=\frac12\sum_i[X_i,B]^*[X_i,B]$.

For a bounded periodic Hermitian matrix-valued function $A$, let $\Gamma=\id_{\{A-P^2>0\}}$. For bounded real momentum multipliers $Y$, the quadratic form $j(Y)\coloneqq\frac12\tau\Gamma[Y,[Y,A]]$
is nonnegative. Indeed, $Y$ commutes with $P^2$ and the spectral sum for $A-P^2$ has weights $s-t$ for $s>0\geq t$. Hence, $\tau\Gamma R_l(A)=j(u_l)+j(v_l)\geq0$.

\begin{lemma}[Spectral comparison]\label{shifted}
Let $V\geq0$ be a bounded periodic matrix-valued function and $1\leq \gamma\leq3/2$. For $u\geq0$ write $X=V-uI$ and $\Gamma=\id_{\{X-P^2>0\}}$. There are a constant $C_{\rm cut}(d)>0$ depending only on $d$ and a measurable majorant $M_\gamma$ such that
\begin{equation}\label{absolute}
 |\D_1([V]_J-uI)|+\sum_{\lambda>8u}\tau\Gamma R_\lambda(X)
 \leq M_\gamma(u)\,,\qquad
 \int M_\gamma\dd\mu_\gamma\leq C_{\rm cut}(d) Q_\gamma(V)
\end{equation}
for $\mu_\gamma$-almost every $u$, simultaneously for all closed intervals $J\subset[0,\infty)$, including the whole half-line.
\end{lemma}

Taking $J=[0,\infty)$ gives~\eqref{eq:reversetrial}. Section~\ref{sec:join} also needs the truncations and the sum over cuts. The same local projections give a trial state for the upper bound on the deficit and a comparison with the maximizing projection for the lower bound. We restore the shift in Subsection~\ref{sec:signed}.

\subsection{Local projections}\label{sec:reverse}

Until we integrate over the shifts, we work at exponent one, so $q=1+a$ with $a=d/2$. Scaling~\eqref{translation} gives
\begin{equation}\label{eq:reverseincrement}
 \ave{|F(x+y)-F(x)|_2^2}_x\lesssim_d (1+m|y|^2)\mathcal E_m(F)\,.
\end{equation}
For $M_l=[V/l]_{1/8,8}$ and $W_l=lM_l$, set $E_l=E_l(V)=l^q\mathcal E_l(M_l)$. Then
\begin{equation}\label{eq:reverseclips}
 \sum_l l^{\gamma-1}E_l\lesssim_d  Q_\gamma(V)\,\qquad 1\leq \gamma\leq3/2\,.
\end{equation}
Indeed, expand $M_l=I/8+\sum_{j=-3}^{2}2^j c_{2^jl}(V)$, use Cauchy--Schwarz, and average~\eqref{eq:reverseincrement} over $|y|\leq1/\sqrt l$ with $m=2^jl$.

Choose a smooth nonnegative $f$ supported in $(1/2,2)$ with $\sum_l f(t/l)^2=1$ for $t>0$. Refine $f(|p|^2)$ by a smooth square partition on the balls of Section~\ref{sec:model}, obtaining real symbols $\chi_i$ with $\sum_i\chi_i(p)^2=f(|p|^2)^2$. For both partitions, normalize bumps by the square root of the sum of their squares, starting with a positive cover. Derivative bounds are computable using rescaled copies of $\exp(-1/(1-t^2))$ on $(-1,1)$, extended by zero, and maximizing $s^j e^{-s}$. Let $h_i$ denote the corresponding extensions of $|p|^2$. For $\alpha=(l,i)$ set
\begin{gather*}
 X_\alpha\coloneqq\chi_\alpha(P)
 \qquad \text{with}\quad \chi_\alpha(p)\coloneqq\chi_i(p/\sqrt l)\,,\\
 L_\alpha\coloneqq l h_i(P/\sqrt l)-W_l
 \qquad\text{and}\qquad \Pi_\alpha\coloneqq\id_{\{L_\alpha<0\}}\,.
\end{gather*}

The sign in $\Pi_\alpha$ reflects our choice of kinetic energy minus potential for $L_\alpha$. At $l=1$, the operator $-L_\alpha=M_1-h_i(P)$ is precisely the operator $A$ of Lemma~\ref{lem:local}.

We record one freezing estimate for both the trial state and the converse bound. Work first at $l=1$. Let $J$ be a real smooth symbol supported in the ball where $h_i(p)=|p|^2$, and let $B$ be a Hermitian matrix-valued function with $|B|_{\ope}\leq 8$ commuting pointwise with $M_1$. For $\Phi(t)=\id_{\{t>0\}}$ or $t_+$, we have
\begin{equation}\label{eq:reversefrozen}
 \begin{split}
 \tau B J(P)\Phi(-L_\alpha)J(P)
 &=\ave{\int_{\R^d}J(p)^2\tr\big(B(x)\Phi(M_1(x)-|p|^2)\big)
 \frac{\dd p}{(2\pi)^d}}_x\\
 &\quad+O\big(E_1+\mathcal E_1(B)\big)\,.
 \end{split}
\end{equation}
Indeed, use~\eqref{eq:columns} and freeze at $M_1(x)$ in~\eqref{eq:two}. The quadratic error costs $O(E_1)$ and the linear term is controlled by the exchange of endpoints after Lemma~\ref{lem:local}. The same formula holds with $M_1$ replaced throughout by any periodic Hermitian matrix-valued function $M$ of operator norm at most eight, replacing $E_1$ by $\mathcal E_1(M)$. For $B$ a bounded Lipschitz function of $M_1$ the whole error is $O(E_1)$. Returning to scale $l$ multiplies the trace per volume by $l^a$ and each energy by $l$. Thus, for the pressure on a patch the error is $O(E_l)$.
 
\subsection{A trial for \texorpdfstring{$\gamma=1$}{gamma = 1}}
Testing at $A$ with a state constructed from $B_+$ will allow us to smooth $V$ once for all shifts in Subsection~\ref{sec:signed}.

\begin{lemma}
There is a constant $C_{\rm trial}(d)>0$ depending only on $d$ such that for all bounded periodic Hermitian matrix-valued functions $A$ and $B$ we have
\begin{equation}\label{signedlower}
 \D_1(A)\leq C_{\rm trial}(d)\left(\|\nabla B_+^{a/2}\|_2^2+
 \ave{\tr (A-B)^2(A_+^{a-1}+B_+^{a-1})}\right).
\end{equation}
In particular, we have $\D_1(A)\leq C_{\rm trial}(d)\|\nabla A_+^{a/2}\|_2^2$.
\end{lemma}

\begin{proof}
Form the preceding packets with $V=B_+$ and set $G=\|\nabla V^{a/2}\|_2^2<\infty$. We apply the same dyadic partition of unity to the eigenvalues of $V(x)$ and set $\phi_s(x)=f(V(x)/s)$. By difference quotients and integration along segments,
$$
 \sum_l\big(E_l+l^a\|\nabla\phi_l\|_2^2\big)
 \lesssim_d \sum_l l^a\|\nabla M_l\|_2^2\lesssim_d  G\,.
$$
Indeed, $l^{a/2}M_l$ is uniformly Lipschitz as a function of $V^{a/2}$ on its active interval and these intervals have bounded overlap, so the scalar bound follows by summing covered lengths. Use the two spectral bases.

Set $\Omega_{\alpha s}$ equal to zero for $s\leq l/4$, to $\Pi_\alpha$ for $l/2\leq s\leq2l$, and to the identity for $s\geq4l$. Then
$$
 \Gamma_*=\sum_{\alpha,s}\phi_s X_\alpha\Omega_{\alpha s} X_\alpha\phi_s
 \leq\sum_s\phi_s^2=\id_{\{B>0\}}\,.
$$
For $Y=X_\alpha\Omega_{\alpha s}$, compute the energy on the columns of $\phi_sY$ using $P_j\phi_sY=\phi_s P_jY-i(\partial_j\phi_s)Y$. For terms without derivatives of $\phi_s$, apply~\eqref{eq:reversefrozen} on the three middle bands with symbols $\chi_i$ and $p_j\chi_i$ in rescaled variables. The error is $O(E_l)$. Indeed, the potential and kinetic weights in units of $l$ are $M_l\phi_s^2,\phi_s^2$, bounded Lipschitz functions of $M_l$. On the full and empty bands the formula is exact by the supports. The leading integrand in all cases is $\chi_\alpha(p)^2\tr\phi_s^2(V-|p|^2)_+$.

The diagonal of $(P_jY)Y^*$ after freezing is Hermitian and commutes with $\phi_s$, so the imaginary part of its trace against $(\partial_j\phi_s)\phi_s$ vanishes. On the middle bands~\eqref{eq:one} and matrix Hilbert--Schmidt duality bound the cross term by $K_{1} l^{a/2}\sqrt{E_l}\|\nabla\phi_s\|_2$. The derivative square costs at most $K_{2} l^a\|\nabla\phi_s\|_2^2$ since $YY^*\leq X_\alpha^2$. Sum first over $l\leq2s$. These bounds apply to finite subsums and the trace is at most $K_{3}\sum_s s^a\ave{\tr\phi_s^2}$, while $YY^*\leq X_\alpha^2$ and the product rule bound the kinetic trace by $K_{4}\sum_s(s^{a+1}\ave{\tr\phi_s^2}+s^a\|\nabla\phi_s\|_2^2)<\infty$. Thus, exhaustion gives
$$
 L^{\cl}_{1,d}\ave{\tr V^{a+1}}-\tau(B-P^2)\Gamma_*\lesssim_d  G\,.
$$
For $D=A-B$, the same freezing of $YY^*$ in $\tau D\Gamma_*$ gives the classical density $(a+1)L^{\cl}_{1,d}V^a$ after summation. Only the middle bands incur an error. By~\eqref{eq:one} this is at most
$$
 K_{5}\sum_{l/2\leq s\leq2l} l^{(a-1)/2}\sqrt{E_l}\|D\phi_s\|_2
 \lesssim_d \sqrt G\,\|D V^{(a-1)/2}\|_2\,,
$$
where the sum runs over both heights. Finally the Taylor remainder of $t_+^{a+1}$ from $w$ to $v$ is bounded by $K_{6,d}(v-w)^2(v_+^{a-1}+w_+^{a-1})$. Apply this in two eigenbases. The linear terms cancel and Young's inequality proves~\eqref{signedlower}.
\end{proof}

\subsection{Testing the local operators}
Take $V\geq0$ and let $\Gamma$ be a periodic orthogonal projection with finite particle and kinetic trace per volume. Recall from Subsection~\ref{sec:match} that $\mathcal G_1(V,\Gamma)=L^{\cl}_{1,d}\ave{\tr V^{a+1}}-\tau(V-P^2)\Gamma$. We keep $\Gamma$ arbitrary because the maximizing projection for a signed potential need not maximize the pressure for its positive part.
Write $V=W_l+U_l^+-U_l^-$ with $U_l^+=(V-8l)_+$, $U_l^-=(l/8-V)_+$.

If $L$ is self-adjoint, $\Pi=\id_{\{L<0\}}$, $X=X^*$ is bounded with $\||L|^{1/2}X\|_{2,\tau}<\infty$, and $\Gamma$ is a projection, then
\begin{equation}\label{eq:calibration}
 \tau\Gamma XLX\Gamma+\tau XL_-X
 =\big\||L|^{1/2}(X\Gamma-\Pi X)\big\|_{2,\tau}^2\,.
\end{equation}
For $X=I$ in finite dimensions, this is the squared distance between two projections weighted by $|L|$. In general
$X\Gamma-\Pi X=(I-\Pi)X\Gamma-\Pi X(I-\Gamma)$.
The terms act on orthogonal initial spaces and measure occupation above zero and vacancies below zero, respectively. In our applications $X$ and $LX$ have finite squared norm per unit volume by the compact momentum support of $X$ and boundedness of the potential.

Write $D_\alpha=X_\alpha\Gamma-\Pi_\alpha X_\alpha$, $\Gamma'=1-\Gamma$. Choose a smooth $F$ with $0\leq F\leq1$, equal to one up to $1/32$, and zero from $1/16$ onwards. Set $F_l=F(V/l)$ and
\begin{align*}
 S_l&\coloneqq\sum_i\big\||L_\alpha|^{1/2}D_\alpha\big\|_{2,\tau}^2\,,&
 H_l&\coloneqq l\sum_i\|F_lX_\alpha\Gamma\|_{2,\tau}^2\,,\\
 S&\coloneqq\sum_l S_l\,,&
 H_*&\coloneqq\sum_l H_l\,,\\
 T&\coloneqq\sum_\alpha\tau\Gamma' X_\alpha U_l^+ X_\alpha\Gamma'\,.
\end{align*}
Here $S$ measures the weighted difference of the occupations. The other two terms distinguish particles where $V$ is small compared with $l$ ($H_*$) and vacancies where $V$ exceeds $8l$ ($T$). Keeping both terms will allow us to estimate the error from the momentum partition. We claim that
\begin{equation}\label{eq:restore}
 S+\frac{H_*}{16}+T\leq \mathcal G_1(V,\Gamma)+K_{1} Q_1(V)+\tau\Gamma R_X(V)\,.
\end{equation}
In fact the frozen sum for $\tau X_\alpha((L_\alpha)_-+U_l^+)X_\alpha$ is the semiclassical expression on that patch, since $(W_l-|p|^2)_++U_l^+=(V-|p|^2)_+$ there. The error is at most $K_{2} E_l$ by the positive-part case of~\eqref{eq:reversefrozen}. Sum~\eqref{eq:calibration} and use $V=W_l+U_l^+-U_l^-$ and $U_l^-\geq l F_l^2/16$. The kinetic terms sum exactly. The sums are justified by the finite kinetic trace of $\Gamma$, by $W_l\leq8l\leq16|p|^2$ on the patch, and by summability of the frozen terms and errors.

We estimate the partition error and the cuts together. For any finite set $\Lambda$ of dyadic heights, let $R=R_X+\sum_{\lambda\in\Lambda}R_\lambda$. We will show that
\begin{equation}\label{eq:rx}
 \tau\Gamma R(V)\leq \frac{H_*}{64}+K_{3}\big(Q_1(V)+\sqrt{Q_1(V)(S+H_*+T)}\big)\,.
\end{equation}

Add $\sum_{\lambda\in\Lambda}\tau\Gamma R_\lambda(V)$ to both sides of~\eqref{eq:restore} and apply~\eqref{eq:rx}. By Young's inequality the square root term costs at most $(S+H_*+T)/64+K_{4,d}Q_1(V)$. Exhausting the cuts with positive contributions gives
\begin{equation}\label{packet}
 \frac{H_*}{32}+\sum_l[\tau\Gamma R_l(V)]_+
 \leq \mathcal G_1(V,\Gamma)+K_{5,d} Q_1(V)\,.
\end{equation}
Thus, the same estimate bounds the deficit from below and controls the cuts even for a projection chosen at a signed potential.

It remains to prove~\eqref{eq:rx}. We begin with momenta whose kinetic energy is much smaller than the potential height. The semiclassical occupation there is full, so we estimate vacancies using $T$. For the remaining momenta we will use $H_*$ and $S$.

\subsection{Small momenta at large potential values}
Using the same $f$ again, set $Y_s=\sqrt V f(V/s)$, $V_s=Y_s^2$, and $Z_s=\sum_{l\leq s/256,i}X_\alpha^2$. The last multiplier is a fixed smooth cutoff at scale $\sqrt s$, equal to one near zero. For $l\leq s$ we have
\begin{equation}\label{eq:ypacket}
 \|[Y_s,X_\alpha]\|_{2,\tau}^2\lesssim_d s l^a (1+\frac sl)\mathcal E_s(M_s)
 \lesssim_d \left(\frac ls\right)^{a-1} E_s\,.
\end{equation}
Indeed, $Y_s/\sqrt s$ is a fixed Lipschitz function of $M_s$. Integrate the squared kernel of the commutator using~\eqref{eq:columns} and~\eqref{eq:reverseincrement}. The same estimate holds for $u_l,v_l-1$, and for $Z_s$ at scale~$s$.

Set $B_s=\|Y_s Z_s\Gamma'\|_{2,\tau}^2$. We first show $\sum_s B_s\lesssim_d (T+Q_1(V))\,.$
Commute $Y_s$ past the first factor of each $X_\alpha^2$ in $Z_s$. Since $\sum_\alpha X_\alpha^2=I$, the row of the $X_\alpha$ and its adjoint are contractions. Thus, we obtain
$$
 B_s\leq 2\sum_{l\leq s/256,i}\left(\|Y_sX_\alpha\Gamma'\|_{2,\tau}^2
 +\|[Y_s,X_\alpha]\|_{2,\tau}^2\right).
$$
Now use~\eqref{eq:ypacket}, $a>1$ and $\frac34\sum_{s\geq256l}V_s\leq U_l^+$.

For either partition $\sigma=X$ or $(u_\lambda,v_\lambda)$, we have $\tau Z_s R_\sigma(V_s)Z_s=0$ by cyclicity. Passing to the complementary projection gives
\begin{align*}
 \tau\Gamma Z_s R_\sigma(V_s)Z_s
 &=\sum_j\|Y_s\sigma_j Z_s\Gamma'\|_{2,\tau}^2-B_s
 \leq 2\sqrt{B_s}\,b+b^2\,,\\
 b^2&\coloneqq\sum_j\|[Y_s,\sigma_j]Z_s\|_{2,\tau}^2\,.
\end{align*}
Indeed, commute $Y_s$ through $\sigma_j$ and use the triangle inequality in the direct sum. For $X$ we have $b^2\lesssim_d E_s$ by~\eqref{eq:ypacket} and $a>1$, using $[Y_s,X_\alpha]Z_s=-X_\alpha[Y_s,Z_s]$ for $l>s/64$. For the pair the sandwiched remainder vanishes when $\lambda\geq s$, and otherwise $b^2\lesssim_d (\lambda/s)^{a-1} E_s$. Summing first in $\lambda$ and then in $s$ by Cauchy--Schwarz gives the bound $K_{1}(Q_1(V)+\sqrt{Q_1(V)T})$ in both cases.

\subsection{The remaining momenta}
Recall that $R$ is the sum of the partition error $R_X$ and the errors $R_\lambda$ from cutting for $\lambda\in\Lambda$. Write $R_\sigma$ for the contribution of one such partition $\sigma$. Insert the squared partition on both sides of $R_\sigma(V)$. By conjugation we may take $\alpha=(l,i)$, $\beta=(m,j)$ with $m\leq l$ and set $r=m/l$. Expand the subtracted $Z_s R(V_s)Z_s$ directly using the defining sum for $Z_s$. This removes precisely $s\geq256l$ on the pair. For each partition $\sigma$ the expansion is justified by $\|Z_s R_\sigma(V_s)Z_s\|_{1,\tau}\leq2\tau Z_s^2 V_s\lesssim_d s^a\ave{\tr V_s}$, summable over $s$. The remaining matrix-valued function is $G_l(V)\coloneqq\sum_{s<256l} V_s\,.$
The scalar function $G_l$ agrees with the identity up to $128l$, vanishes above $512l$, and has uniformly bounded derivative. The pairing to estimate is
\begin{equation*}
 \mathrm{Re}\tau B(G_l(V))^* X_\alpha\Gamma X_\beta\qquad \text{with}\quad B(U)\coloneqq X_\alpha R_\sigma(U)X_\beta\,.
\end{equation*}
In momentum space, $B(U)$ has symbol $\chi_\alpha(p)\chi_\beta(p')\mathfrak d(p,p')$ multiplying $\widehat U(p-p')$, with $\mathfrak d(p,p')\coloneqq \frac12\sum_j(\sigma_j(p)-\sigma_j(p'))^2\,,$
where the $\sigma_j$ are the finer partition or the two cutoffs at $\lambda$. In the latter case the symbol vanishes unless $m/4\leq\lambda\leq2l$, giving at most $K_{1}(1+|\log r|)$ cuts. Equivalently $\mathfrak d=1-\sum_j\sigma_j(p)\sigma_j(p')$. In this form only boundedly many products occur, with smooth factors on each patch in its own units. All expansions may first be made with finite outer partitions and a finite list of $s$. For fixed outer cutoffs, the sums in $s$ converge in operator norm. The outer partitions tend strongly to the identity and the terms removed above have summable trace norms after sandwiching. The estimates below give absolute summability of the remaining pairings.

Fix a dyadic $0<\theta<1/64$. Constants are annihilated, so use
\begin{equation*}
 B(G_l(V))=B(U_{lm}(V))-B((\theta m-V)_+)\qquad \text{with}\quad
 U_{lm}(t)\coloneqq G_l(t)-\min(t,\theta m)\,.
\end{equation*}
On the last term, insert $F_l,F_m$ next to the potential factor. For a multiplier $Y$ equal to the identity or to a factor $\sigma_j(P)$,
$$
 \|F_l Y X_\alpha^2\Gamma\|_{2,\tau}
 \leq\|Y X_\alpha F_l X_\alpha\Gamma\|_{2,\tau}+\|[F_l,YX_\alpha]\|_{2,\tau}
 \lesssim_d l^{-1/2}(H_l+E_{l/16})^{1/2}
$$
by the kernel argument of~\eqref{eq:ypacket}, since $F_l$ is a Lipschitz function of $M_{l/16}$. The other end has the analogous estimate. Consequently, the cost is at most
$$
 K_{2}\theta\sqrt r\,(H_l+E_{l/16})^{1/2}(H_m+E_{m/16})^{1/2}\,.
$$
Sum first at fixed $r$ by Cauchy--Schwarz and then over $r$, allowing for the logarithmic count. Choose $\theta$ so small that the result is at most $H_*/64+K_{3} Q_1(V)$.

For the remaining term we need only increments of length at most $l^{-1/2}$. Put $b=(a-1)/2>0$ and $A_m=\sum_{s\geq\theta m}(m/s)^b E_s$. For $m\leq l$, set $U=[V]_{\theta m,512l}$. Then
\begin{equation}\label{eq:Asum}
 m^{a-1}\sup_{|z|\leq l^{-1/2}}\|U(\cdot+z)-U\|_2^2\lesssim_{d,\theta}  A_m\,,
 \qquad \sum_m A_m\lesssim_{d,\theta}  Q_1(V)\,.
\end{equation}
Indeed, $U=\theta m I+\sum_{\theta m\leq s<512l}s c_s(V)$. Since $c_s(V)$ is a $1$-Lipschitz function of $M_s$ and $s|z|^2\leq512$, the triangle inequality and~\eqref{eq:reverseincrement} bound the square root on the left by $K_{4}\sum_s(m/s)^b\sqrt{E_s}$ over this range. The Cauchy--Schwarz inequality and geometric summation in either index give both claims by~\eqref{eq:reverseclips}.

\subsection{Comparison of two occupations}
Recall that $l$ and $m$ are the two kinetic energy scales, with $m\leq l$ and $r=m/l$. Since there are $O(1+|\log r|)$ cuts for each pair, any positive power of $r$ will suffice for summation over dyadic ratios. Dilate to $l=1$, dividing energies by $l$. A trace energy per unit volume is then divided by $l^{a+1}$, as are $A_m$ and all the other costs above. Until we restore units, set
$$
 A=L_\alpha\,,\quad D=L_\beta\,,\quad C_0=X_\alpha X_\beta\,,\quad
 K=X_\alpha\Gamma X_\beta-\Pi_\alpha C_0\,.
$$
Only $r>1/4$ can give $C_0\neq0$. The identity $K=D_\alpha X_\beta=X_\alpha D_\beta^*+C_0\Pi_\beta-\Pi_\alpha C_0$ gives
\begin{equation}\label{eq:Ks}
 \|K\|_{\ope}\leq 2\,,\qquad
 \||A|^{1/2}K\|_{2,\tau}^2+\|K|D|^{1/2}\|_{2,\tau}^2
 \lesssim_d (S_1+S_r+E_1+E_r)\,.
\end{equation}
Only the difference $C_0\Pi_\beta-\Pi_\alpha C_0$ needs explanation. By~\eqref{eq:calibration}, its squared norm with right weight $|D|^{1/2}$ is
$\tau\Pi_\alpha C_0 D C_0\Pi_\alpha+\tau C_0D_-C_0$.
Apply~\eqref{eq:reversefrozen} at the two scales with symbols $C_0(p)$ and $p_j C_0(p)$. The potential weight $rM_r$ commutes with $M_1$ and $\mathcal E_1(rM_r)\lesssim_d E_r$ since $r>1/4$ on overlap. The frozen terms cancel because both truncations preserve the comparison of $V$ with $|p|^2$ there.

We use the two orders of vanishing of $\mathfrak d$ separately. One gives a spatial difference controlled by~\eqref{eq:Asum}. The other leaves a factor $|p-p'|$ to compensate for the overlap of nearly coincident shells in Subsection~\ref{sec:two}. We use the same spatial differences for all $0<r\leq1$. Write $U=U_{1r}(V)$ and let $\mathcal B_b(g)$ have momentum kernel $b(p,p')\widehat g(p-p')$ at each phase. Since $\mathfrak d$ vanishes to second order on the diagonal, we can write
$$
 B(U)=\sum_{n=1}^d\mathcal B_{b_n}(g_n)\,,\qquad
 g_n(x)=U(x+e_n)-U(x)\,,\qquad
 |b_n(p,p')|\lesssim_d \min(1,|p-p'|)\,.
$$
To see this, include the patch cutoffs before expanding. The symbol
$\mathfrak b(p,p')=\chi_\alpha(p)\chi_\beta(p')\mathfrak d(p,p')$
is smooth after extension by zero, with uniformly bounded derivatives in $(p,p'/\sqrt r)$ by the product formula for $\mathfrak d$. Both $\mathfrak b$ and its first derivatives vanish on the diagonal. For $\xi=p-p'$, the fundamental theorem of calculus therefore gives
$$
 b_n(p,p')=\frac{\xi_n}{e^{i\xi_n}-1}
 \int_0^1\partial_{1,n}\mathfrak b(p'+t\xi,p')\dd t
$$
on the patches. More precisely, multiply the right side by smooth cutoffs equal to one on the two supports and supported in slightly larger patches where the kinetic symbols still equal $|p|^2$. This preserves the identity since $\sum_n(e^{i\xi_n}-1)b_n=\mathfrak b$ before cutting off. The quotient is smooth for $|\xi_n|<2\pi$, including at zero, and the integral is $O(|\xi|)$ by the second derivative bound.

Expand the integral times the quotient on this support in a Fourier series in $(p,p'/\sqrt r)$ after smooth extension. Restoring the cutoffs gives products $J(p)\overline{J'(p')}$ with rapidly decreasing coefficients and at most polynomial growth of the packet seminorms. We sum these products before using diagonal cancellation.

Fix $n$, abbreviate $\mathcal B_{b_n}$ by $\mathcal B$ and write $g=g_n$. Since $U_{1r}$ is uniformly Lipschitz and constant on each side of $[\theta r,512]$, we obtain from~\eqref{eq:Asum}
$$
 \|g\|_2^2\lesssim_d r^{1-a} A_r\,,\qquad
 \|h\|_2^2\lesssim_d A_1\,,\qquad \text{where}\quad h=(I-F_1)g\,.
$$
For the second bound, a left eigenvalue $t$ of $V(x)$ contributing to $h$ satisfies $t\geq1/32$. For any $w\geq0$, we have
$|U_{1r}(t)-U_{1r}(w)|\lesssim_d |[t]_{\theta,512}-[w]_{\theta,512}|$,
since $\theta<1/64$ and $U_{1r}$ is constant above $512$. Use the two spectral bases and~\eqref{eq:Asum} at scale one.

For $F_1g$, insert $\Gamma^2=\Gamma$ and apply the trace Cauchy--Schwarz inequality to each product. Commuting $F_1$ past $J(P)$ costs $K_{1}\sqrt{E_{1/16}}$ as in~\eqref{eq:ypacket}. The right packet has squared column norm $O(r^a)$, so
$$
 |\tau\mathcal B(F_1g)^*X_\alpha\Gamma X_\beta|
 \lesssim_d (H_1+E_{1/16})^{1/2}r^{a/2}\|g\|_2
 \lesssim_d \sqrt{r A_r(H_1+E_{1/16})}\,.
$$
For $h$, replace $X_\alpha\Gamma X_\beta$ by $K$. The error satisfies
\begin{equation}\label{eq:firstfrozen}
 |\tau\mathcal B(h)^*\Pi_\alpha C_0|\lesssim_d \sqrt{r E_1 A_1}\,.
\end{equation}
Indeed, when $C_0\neq0$, both packet scales are bounded away from zero. In the column formula, freeze $\Pi_\alpha$ at $M_1(x)$ between $J_x$ and $C_0J'_x$. By~\eqref{eq:one} with $Y=J_x h(x)$ and packet $C_0J'_x$, the error is bounded after averaging by $K_{2}\|h\|_2\sqrt{E_1}$. The frozen projection is a Fourier multiplier, so the sum of the frozen terms contains the factor $\overline{b_n(p,p)}=0$.

\subsection{Two short spectral intervals}\label{sec:two}

Recall that $A=L_\alpha$ and $D=L_\beta$ are the local operators at scales $1$ and $r$. The two weights in~\eqref{eq:Ks} lose control of $K$ only where both absolute energies are small. For constant potentials the two momenta then lie in thin spherical shells. We exploit their intersection by keeping the left interval sharp and enlarging the right one just enough to localize in space. Write $b=b_n$ and $\mathcal B=\mathcal B_b$ as above.

\begin{lemma}\label{lem:paired}
Fix $A_0>0$. For the local operators $A$ and $D$ above, let~$g$ be a bounded periodic matrix-valued function and~$K$ a periodic operator of finite mean Hilbert--Schmidt norm with~$\|K\|_{\ope}\leq A_0$ and
$$
 \||A|^{1/2}K\|_{2,\tau}^2+\|K|D|^{1/2}\|_{2,\tau}^2\leq A_0(W+S_*)\,,
 \qquad W\geq\|g\|_2^2+E_1+E_r\,,\quad S_*\geq0\,.
$$
Then there is a constant $C_{\rm pair}$, depending only on $A_0$, $d$ and the fixed cutoffs, such that
\begin{equation}\label{eq:paired}
 |\tau\mathcal B(g)^* K|\leq C_{\rm pair} r^{1/8}\sqrt{W(W+S_*)}\,.
\end{equation}
\end{lemma}

\begin{proof}
For dyadic $\delta>0$, set
$$
 P_\delta=\id_{\{|A|\leq\delta\}}\,,\qquad Q_\delta=\id_{\{|D|\leq\delta\}}\,,
 \qquad \mathcal R_\delta Z=P_\delta ZQ_\delta\,,\qquad
 \Delta_\delta=\mathcal R_\delta-\mathcal R_{\delta/2}\,.
$$
Left and right spectral projections commute on the Hilbert space with norm $\|\cdot\|_{2,\tau}$. On each difference at least one absolute energy exceeds $\delta/2$, so
$$
 \|\Delta_\delta K\|_{2,\tau}^2\lesssim_{A_0} (W+S_*)/\delta\,.
$$
Each product in $b$ contributes $\int_{\R^d}J_x g(x)(J'_x)^*\dd x$ to $\mathcal B(g)$. By~\eqref{eq:columns}, we average the center over the torus in traces per volume. By~\eqref{eq:restriction} and scaling, we find
$$
 \|P_\delta J_x\|_{\ope}\lesssim_d \sqrt\delta\,,\qquad
 \|Q_\delta J'_x\|_{\ope}\lesssim_d r^{a/2}\min\{1,\sqrt{\delta/r}\}\,.
$$
Using the second bound on the columns of $Q_\delta J'(P)g^*$ and boundedness of $J(P)$ gives
\begin{equation}\label{eq:singlewindow}
 \|\mathcal R_\delta\mathcal B(g)\|_{2,\tau}^2
 \lesssim_d \min\{r^a,r^{a-1}\delta\}W\,.
\end{equation}
In particular, the differences exhaust $\mathcal B(g)$ as $\delta$ ranges over all dyadic heights. For $\delta\geq1$, the Cauchy--Schwarz inequality gives the summable factor $r^{a/2}\delta^{-1/2}$ in~\eqref{eq:paired}.

For small $\delta$, the factor $\sqrt\delta$ from~\eqref{eq:singlewindow} merely cancels the loss $\delta^{-1/2}$ in the bound on $\Delta_\delta K$. To sum over $\delta$, we need an additional power. We obtain it from the second spectral restriction when the ratio $r$ alone does not suffice.

We choose $R$ to balance the errors $\delta^{5/4}R$ and $\delta/R$ from freezing and localization below. Both then equal $\delta^{1+1/8}$. We choose $\rho$ so that the kernel bounds cost at most $\delta^{-1/16}$. For $\delta<1$, put
$$
 j=3d+24\,,\qquad \rho=\delta^{1/(32j)}\,,\qquad R=\delta^{-1/8}\,.
$$
We seek a factor $r^{1/8}\rho^{1/8}$ on each difference. If $r\leq\rho$,~\eqref{eq:singlewindow} already suffices since $r^{a-1}\leq r^{1/4}\rho^{1/4}$. Hence assume $r>\rho$. In particular $(r\rho)^{-j}\leq\delta^{-1/16}$.

Split $g=g_0+g_1$ at singular value $\delta^{3/4}$, retaining the smaller values in $g_0$. For $g_1$, use both column bounds and $\ave{|g_1|_1}\leq\delta^{-3/4}W$ to get
$$
 \|\mathcal R_\delta\mathcal B(g_1)\|_{1,\tau}
 \lesssim_d r^{(a-1)/2}\delta\ave{|g_1|_1}
 \lesssim_d r^{1/4}\delta^{1/4} W\,.
$$
Indeed, split $g_1=U|g_1|^{1/2}|g_1|^{1/2}$ by polar decomposition and apply the trace Cauchy--Schwarz inequality to the two factors. The same bound up to a factor two holds on $\Delta_\delta$, so we may pair with $K$ in operator norm.

For $B_0=\mathcal B(g_0)$ the product expansion gives $\|B_0\|_{\ope}\lesssim_d \delta^{3/4}$. Since $\delta\leq\rho$, we have
$$
 \|\mathcal R_\delta B_0\|_{2,\tau}^2
 \leq \tau B_0^*P_\delta B_0\zeta(D/\rho)\,,\qquad
 \text{where}\quad \zeta(t)=2/(1+t^2)\,.
$$
Expand the second $B_0$ in columns at $x$ and average $u$ over $B_R(x)$. Write $D^u,A^u,P_\delta^u$ for the operators frozen at $u$.

The weight $\zeta(D/\rho)$ is a linear combination of $T_\pm(D)=\rho(D\pm i\rho)^{-1}$. On the right patch, integration by parts in $p/\sqrt r$ gives
$$
 |(T_\pm(D^u)J'_x)(y)|_{\ope}
 \lesssim_{d,n} r^a\rho^{-n}\langle\sqrt r(y-x)\rangle^{-n}
 \qquad\text{for}\quad 0\leq n\leq j\,,
$$
since each derivative costs at most $K_{1}/\rho$. By the resolvent identity, the difference on $J'_x$ is bounded in Hilbert--Schmidt norm by $\rho^{-1}\|(D-D^u)T_\pm(D^u)J'_x\|_{\mathfrak S^2}$. Taking $n=d+2$ and applying~\eqref{eq:reverseincrement} to $rM_r$, we bound its mean square over $x,u$ by
$$
 K_{2}\rho^{-2n-2} r^{a+1} E_r
 \int_{\R^d}\frac{1+rR^2+r|z|^2}{\langle\sqrt r z\rangle^{2n}}\dd z
 \lesssim_d \rho^{-2j} R^2 E_r\,.
$$
Since $\|B_0^*P_\delta J_x\|_{\ope}\lesssim_d \delta^{5/4}$, the Cauchy--Schwarz inequality against $g_0(x)$ bounds the cost of freezing $D$ by $K_{3}\delta^{5/4}R\rho^{-j}W$.

Expand the first $B_0$ at $y$. The same kernel estimate with $n=j$ and the extra smooth packet symbol gives
$$
 \|(J'_x)^*\zeta(D^u/\rho)J'''_y\|_{\ope}
 \lesssim_d (r\rho)^{-j}\langle x-y\rangle^{-j}\,.
$$
For the left packet,~\eqref{eq:sharpfreeze} with $Y=J''_y Z$, $|Z|_2=1$, bounds
$|(J''_y)^*(P_\delta-P_\delta^u)J_x|_2$ by
$K_{4}\delta\langle x-y\rangle^{2(d+10)} w_{M_1(u)}(x)$.
The mean square of $w_{M_1(u)}(x)$ over $x,u$ is $O(R^2 E_1)$ by~\eqref{eq:reverseincrement}. Use $|g_0(y)|_{\ope}\leq\delta^{3/4}$, integrate in $y$, and apply Cauchy--Schwarz to $|g_0(x)|_2$ and the weight. Then this costs $K_{5}(r\rho)^{-j}\delta^{7/4}R W$. Discard $|y-u|>2R$ at further cost $K_{6}(r\rho)^{-j}\delta W/R$, since then $|x-y|>R$, the frozen left kernel has operator norm at most $K_{7}\delta$ and $\ave{|g_0(x)|_2 |g_0(x+z)|_2}_x\leq W$.

Interchanging the averages and putting $g_{u,L}=g_0\id_{B_L(u)}$ leaves the ordinary whole-space trace
$$
 \frac1{|B_R|}\ave{\Tr\mathcal B(g_{u,2R})^* P_\delta^u
           \mathcal B(g_{u,R})\zeta(D^u/\rho)}_u\,.
$$
Indeed, the integrand before averaging is invariant under simultaneous period translations of $x,y,u$. At fixed $u$ diagonalize the left and right potentials separately. For any eigenvalues $\lambda,\mu$ and transfer $\xi$,
$$
 \int_{\{||p|^2-\lambda|\leq\delta\}}
 |b(p,p-\xi)|^2\zeta\left(\frac{|p-\xi|^2-\mu}{\rho}\right)\dd p
 \lesssim_d \delta\rho\,.
$$
Indeed, the squared radius ranges over an interval of length $2\delta$ on a fixed annulus. For $\xi\neq0$, the cosine of the angle with $\xi$ has bounded density since $d\geq3$. The argument of $\zeta$ is affine in this cosine with slope of magnitude $2|p||\xi|/\rho$. Thus, the angular average of the weight is at most $K_{8}\rho\|\zeta\|_1/|\xi|$. The bound $|b(p,p-\xi)|\lesssim_d \min(1,|\xi|)$ also covers $\xi=0$.
Cauchy--Schwarz and Plancherel therefore bound the trace at $u$ by $K_{9}\delta\rho\int_{B_{2R}(u)}|g_0|_2^2$. The normalized mean is at most $K_{10}\delta\rho W$.

The two freezing errors and the discarded tail therefore give
$$
 \|\Delta_\delta B_0\|_{2,\tau}^2
 \lesssim_d W\big(\delta\rho+\delta^{-1/16}(\delta^{5/4}R+\delta/R)\big)
 \lesssim_d \delta\rho W\,.
$$
Indeed, $R=\delta^{-1/8}$ balances the two terms in parentheses and $\delta^{1/16}\leq\rho$. Pairing with $\Delta_\delta K$ gives the factor $\sqrt\rho\leq r^{1/8}\rho^{1/8}$ since $r>\rho$. Summation of the geometric series proves~\eqref{eq:paired}.
\end{proof}

To finish the proof of~\eqref{eq:rx}, apply Lemma~\ref{lem:paired} to $h$ with $W=E_1+E_r+K_{11} A_1$ and $S_*=S_1+S_r$ by~\eqref{eq:Ks}. Both~\eqref{eq:firstfrozen} and the contribution of $F_1g$ carry a factor $\sqrt r$. Restore units and sum at fixed $r$ by~\eqref{eq:Asum} and the Cauchy--Schwarz inequality. Counting the patch partition once and the cuts with $m/4\leq\lambda\leq2l$, we obtain
$$
 K_{12,\theta} r^{1/8}(1+|\log r|)\big(Q_1(V)+\sqrt{Q_1(V)(S+H_*)}\big)\,.
$$
Summing in $r$ and adding the small momenta and the term with $(\theta m-V)_+$ proves~\eqref{eq:rx}.

\subsection{Signed shifts}\label{sec:signed}
\begin{proof}[Conclusion of the proof of Lemma~\ref{shifted}]
We combine~\eqref{signedlower} and~\eqref{packet} using the same comparison potential $B$ for every shift $u$. We take $B$ to be the bounded $W$ from the proof of~\eqref{intrinsic}, with cost at most $K_{1,d}Q_\gamma(V)$. For $X=V-uI$ and $Y=B-uI$, set
$$
 M(u)\coloneqq\|\nabla Y_+^{a/2}\|_2^2+
 \ave{\tr (V-B)^2(X_+^{a-1}+Y_+^{a-1})}\,.
$$
The gradient cost is measurable in $u$ by Fourier truncation. We first show that $\int_{[0,\infty)} M\dd\mu_\gamma\lesssim_d Q_\gamma(V)$. Set $q=a+\gamma$. Integrating the second term gives at most $K_{2,d}\|V^{q/2}-B^{q/2}\|_2^2$ by~\eqref{eq:overlap} and $(v-w)^2(v^{q-2}+w^{q-2})\leq2(v^{q/2}-w^{q/2})^2$ with $ v,w\geq0$. For $\gamma>1$ the squared norm in $L^2(\mu_\gamma)$ of the derivative in $v>0$ of $(v-u)_+^{a/2}$ equals
$$
 \left(\frac a2\right)^2\gamma(\gamma-1)\mathrm B(\gamma-1,a-1)v^{q-3}\lesssim_d  v^{q-3}\,.
$$
The bound is uniform since $a>1$, and holds also at $\gamma=1$. Integrate the derivative and apply Minkowski's inequality. This bounds the norm of the increment by $K_{3,d}|v^{(q-1)/2}-w^{(q-1)/2}|$. Use~\eqref{eq:overlap} on difference quotients and weak lower semicontinuity in the joint space to bound the integrated gradient by $K_{4,d}\|\nabla B^{(q-1)/2}\|_2^2$. Now apply~\eqref{intrinsic}.

Fix a shift with $M(u)<\infty$ and write $A=[V]_J-uI$ and $C=[B]_J-uI$. The cost defining $M(u)$ increases by at most a factor two under this simultaneous truncation. Indeed, $C_+^{a/2}$ is a truncation of $Y_+^{a/2}$, so difference quotients and~\eqref{eq:overlap} give the gradient bound. In the other term, two eigenvalues either coalesce or move closer while their maximum cannot increase.

Consequently,~\eqref{signedlower} gives $\D_1(A)\lesssim_d  M(u)$. Also $Q_1(A_+)\lesssim_d  M(u)$ by~\eqref{intrinsic} with trial $C_+$, since
$$
 |v_+^{(a+1)/2}-w_+^{(a+1)/2}|^2
 \lesssim_d (v-w)^2(v_+^{a-1}+w_+^{a-1})\,.
$$
For the maximizing projection $\Gamma_A$ at $A$, use $\mathcal G_1(A_+,\Gamma_A)=\D_1(A)-\tau\Gamma_A A_-$ in~\eqref{packet}. This gives, with $H_*$ evaluated at $A_+$ and $\Gamma_A$,
$$
 \tau\Gamma_A A_-+H_*/32+\sum_l[\tau\Gamma_A R_l(A_+)]_+
 \leq \D_1(A)+K_{5,d} M(u)\lesssim_d M(u)\,.
$$
This proves the lower bound on $\D_1(A)$ for every $J$. Taking $J=[0,\infty)$ also controls all positive-part cuts. It remains to estimate the contribution of $Z=X_-$ for $\Gamma=\Gamma_X$ and $U=X_+$. For $T=1-u_\lambda$ or $v_\lambda$, insert $\sum_{l,i}X_{l,i}^2=1$ next to $T$. We have $Z\leq u F_l^2$ for the cutoff at $U$. Commuting $F_l$ across $TX_{l,i}$ as in the proof of~\eqref{eq:rx} gives
$$
 \|\sqrt Z\,T\Gamma\|_{2,\tau}
 \lesssim_d \sum_{l\geq\lambda/2}\sqrt{\frac ul}\,(H_l+E_{l/16}(U))^{1/2}
 \lesssim_d \sqrt{\frac u\lambda}\,\sqrt{M(u)}\,.
$$
The symbols are uniformly smooth after scaling since $T$ is constant on patches with $l\gg\lambda$. Expand $u_\lambda=1-(1-u_\lambda)$ in $R_\lambda(Z)$. The cross term costs at most $2\sqrt{\tau\Gamma Z}\,\|\sqrt Z(1-u_\lambda)\Gamma\|_{2,\tau}$ and the other terms are the two squares. Summing $\sqrt{u/\lambda}$ over $\lambda>8u$ gives a uniform bound. At $u=0$ we have $Z=0$. This proves~\eqref{absolute} with $M_\gamma=K_{6,d} M$.
\end{proof}

\section{Joining the intervals after spectral shifts}\label{sec:join}

The intervals in~\eqref{eq:join} for $W_\lambda$ and $W_{2^{k_0}\lambda}$ overlap on $[\lambda/4,4\lambda]$. To count this overlap twice, we supplement the main trial state with two states constructed using the low and high momentum cutoffs $u_\lambda$ and $v_\lambda$ from Section~\ref{sec:packets}.

\begin{proof}[Proof of Proposition~\ref{join}]
By~\eqref{mu}, we may work at exponent one with $X=V-uI$ and $\Gamma=\id_{\{X-P^2>0\}}$. Group the heights as $\lambda=2^{r+jk_0}$, $j\in\Z$, for $r=0,\ldots,k_0-1$. We first join a finite sequence of consecutive cuts $\lambda_1,\ldots,\lambda_n>8u$ in one group, leaving the two outer ends untruncated.

At the cut $\lambda_i$, write $u_i$ and $v_i$ for the two momentum multipliers $u_{\lambda_i}$ and $v_{\lambda_i}$, reserving $u$ for the scalar shift. Set
$$
 S_i=(V-4\lambda_i)_+\,,\qquad B_i=(\lambda_i/4-V)_+\,,
 \qquad A_i=X-S_i+B_i\,.
$$
Thus $A_i$ is the shifted potential on the overlap. Put $B_0=S_{n+1}=0$, $u_0=v_{n+1}=0$ and $v_0=u_{n+1}=I$. For block $i=1,\ldots,n+1$ use
$$
 X_i=X-S_i+B_{i-1}\,,\qquad
 \Gamma_i=C_i\Gamma C_i+U_{i-1}+T_i\,,\qquad C_i=v_{i-1}u_i\,,
$$
where $0\leq U_i\leq u_i^2$, $0\leq T_i\leq v_i^2$, and $U_0=T_{n+1}=0$. The spacing gives $u_{i-1}v_i=0$, so $C_i^2=u_i^2-u_{i-1}^2$ and $\Gamma_i\leq I$.

Pointwise telescoping gives
$\sum_i(X_i)_+^{a+1}=X_+^{a+1}+\sum_{i=1}^n A_i^{a+1}$.
Since $\sum_i C_i^2=I$ and $C_i=v_{i-1}+u_i-I$, the cost of localizing $\Gamma$ is $\sum_i j(C_i)\leq2\sum_{i=1}^n\tau\Gamma R_{\lambda_i}(X)$ by positivity of the quadratic form $j(Y)=\frac12\tau\Gamma[Y,[Y,X]]$ from Section~\ref{sec:packets}. For the truncation cost, discard the favorable $B_{i-1}$ in the main trial and use
$$
 \sum_i\tau S_i C_i\Gamma C_i\leq\sum_i\tau S_i C_i^2
 =\sum_{i=1}^n\tau(S_i-S_{i+1})u_i^2\,.
$$
At the $i$th cut, $U_i$ enters block $i+1$ and $T_i$ enters block $i$. Their respective potentials are
$$
 X_{i+1}=A_i+(S_i-S_{i+1})\qquad\text{and}\qquad X_i=A_i-(B_i-B_{i-1})\,.
$$
Combining these terms and using $0\leq S_i-S_{i+1}\leq S_i$ and $0\leq B_i-B_{i-1}\leq B_i$ gives
$$
 \sum_{i=1}^{n+1}\D_1(X_i)
 \leq\D_1(X)+\sum_{i=1}^n\big(2\tau\Gamma R_{\lambda_i}(X)+e_i\big)\,,
$$
where the cost at a single cut satisfies, for suitable trial states,
\begin{equation}\label{eq:overlaptrial}
 \begin{split}
 e_i&\coloneqq\mathcal G_1(A_i,U_i+T_i)+\tau S_i(u_i^2-U_i)+\tau B_i T_i\\
 &\leq K_1\left(E_{\lambda_i}(V)+
 \sum_{m\geq8\lambda_i}(\lambda_i/m)^{a-1}E_m(V)\right).
 \end{split}
\end{equation}

In addition to the variational cost on the overlap, $e_i$ measures vacancies above the upper truncation and particles below the lower one. Recall from Subsection~\ref{sec:reverse} that $E_m(V)=m^{1+d/2}\mathcal E_m([V/m]_{1/8,8})$.

To prove~\eqref{eq:overlaptrial}, measure energies and the shift $u$ in units of $\lambda_i$. Then $A=A_i$ satisfies $I/8\leq A\leq4I$. Choose a smooth square partition $\chi_j$ with a low member below $|p|^2=1/8$, an exterior member above $4$ and the remaining members on the balls of Section~\ref{sec:model}. Take $\Pi_j=I,0$ on the low and exterior members, respectively, and $\Pi_j=\id_{\{A-h_j(P)>0\}}$ on the balls. Set
$$
 G=\sum_j\chi_j(P)\Pi_j\chi_j(P)\,,\qquad U_i=u_i G u_i\,,\qquad T_i=v_i G v_i\,.
$$
Since $0\leq G\leq I$, these states satisfy the required bounds. Applying~\eqref{eq:reversefrozen} to $A$ with symbols $Y\chi_j$ and $p_kY\chi_j$ for $Y=u_i,v_i$ gives $\mathcal G_1(A,U_i+T_i)\lesssim_d E_1(V)$. Indeed, the frozen contributions add to the full spatial term and the extreme members are exact.

The remaining costs concern particles on $V\leq1/4$ and vacancies on $V\geq4$. In both cases there is a spectral gap on the frozen packet. Let $J_x$ have symbol $Y\chi_j$ on a ball and let $P_c$ project onto a subspace where $A(x)=cI$. For particles take $Y=v_i$, $H=A-h_j(P)$ and $c=1/4-u$ on $|p|^2\geq1$. For vacancies take $Y=u_i$, $H=h_j(P)-A$ and $c=4-u$ on $|p|^2\leq2$. Thus, in these units, the frozen operator $H_c$ obtained by replacing $A$ by $cI$ is at most $-1/2$ on the packet support. For $\Omega=\id_{\{H\geq0\}}$, we have
$$
 \Omega J_xP_c=\int_0^\infty \Omega e^{-tH}(H-H_c)e^{tH_c}J_xP_c\dd t\,.
$$
Indeed, $\Omega$ contains the particle projection and equals the vacancy projection in the respective cases. We take $e^{-tH}$ only on the nonnegative spectral subspace of $H$ and $e^{tH_c}$ only on the packet support. Thus $\Omega e^{-tH}e^{tH_c}J_xP_c$ tends to zero as $t\to\infty$. Integrating its negative derivative gives the identity. Moreover, $\|\Omega e^{-tH}\|_{\ope}\leq1$ and the kernel of $e^{tH_c}J_xP_c$ is bounded in operator norm by $K_{2,N} e^{-t/4}\langle z\rangle^{-N}$ at $x+z$, by integration by parts in momentum. Hence
$$
 \|\Omega J_xP_c\|_{\mathfrak S^2}^2
 \lesssim_d \int_{\R^d}\langle z\rangle^{-d-4}|(A(x+z)-cI)P_c|_2^2\dd z\,.
$$
By~\eqref{eq:reverseincrement}, the particles and the vacancies on $4\leq V<8$ cost $O(E_1(V))$. On $m\leq V(x)<2m$ with $m\geq8$, the last matrix norm is bounded by $4|c_{m/2}(V(x+z))-c_{m/2}(V(x))|_2$ in the two spectral bases. The weight is at most $2m$, so~\eqref{eq:reverseincrement} gives a cost $O(m^2\mathcal E_m(M_m))=O(m^{1-a}E_m)$. Restoring units proves~\eqref{eq:overlaptrial}.

It remains to account for the outer ends. Stop once the upper cap is inactive and the subsequent blocks are constant. For $u>0$, start at the first cut above $8u$. Omitted blocks vanish for $\lambda\leq u/4$. The other omitted heights lie in $(u/4,8u]$. Removing the lower floor of the first retained block only increases its deficit by form order if the preceding height is at most $4u$, since the positive part is unchanged. Otherwise bound both deficits by~\eqref{absolute}. Thus, over all groups the end errors cost at most $K_{3} M_\gamma(u)$, since each exceptional height occurs only once. For $u=0$, send the first cut to zero. At fixed matrix size, free comparison bounds each low block deficit in absolute value by $K_{4}\lambda^{a+1}$, also without its lower floor. Hence the modified first term and the omitted tail vanish.

Finally, each cut occurs in just one group. Before averaging,~\eqref{absolute} controls the sum of the localization costs, and the integrated overlap costs are bounded by
$$
 K_{5,d}\sum_m m^{\gamma-1} E_m(V)\lesssim_d  Q_\gamma(V)
$$
by~\eqref{eq:reverseclips}, since $\mu_\gamma([0,\lambda/8])=\gamma(\lambda/8)^{\gamma-1}$ and $a>1$. The shift integrals and block sums may be interchanged by~\eqref{eq:reversetrial} since each $ c_\ell(V)$ contributes to exactly $k_0+4$ blocks. Dividing by $k_0$ proves~\eqref{eq:join}.
\end{proof}

	\end{document}